\documentclass[11pt,letterpaper]{article}
\usepackage{textcomp}
\DeclareFontFamily{TS1}{cmr}{}
\DeclareFontShape{TS1}{cmr}{m}{n}{<->ssub*lmr/m/n}{}
\usepackage{amsmath,amssymb,amsthm,mathtools,microtype,indentfirst}
\usepackage[hmargin=0.92in,vmargin=0.84in]{geometry}
\usepackage{enumitem,booktabs,needspace,tikz,multicol}
\usetikzlibrary{arrows.meta,positioning,calc,fit,shapes.geometric}
\colorlet{linkBlue}{blue}
\usepackage[colorlinks=true,allcolors=linkBlue,linktoc=all,bookmarksnumbered=true]{hyperref}
\hypersetup{pdftitle={Proof of the Antimagic Labeling Conjecture for Graphs and Digraphs of Large Order},pdfauthor={Yuping Gao and Songling Shan}}
\newtheoremstyle{paperplain}
  {6pt plus 2pt minus 2pt}{6pt plus 2pt minus 2pt}
  {\itshape}{}{\bfseries}{.}{.5em}{}
\theoremstyle{paperplain}
\newtheorem{theorem}{Theorem}[section]
\newtheorem{lemma}[theorem]{Lemma}

\newtheorem{localclaim}{Claim}[section]

\AddToHook{env/localclaim/before}{\Needspace{7\baselineskip}}
\newtheorem*{subclaim}{Subclaim}
\AddToHook{env/subclaim/before}{\Needspace{7\baselineskip}}
\newtheorem{conjecture}[theorem]{Conjecture}
\newtheorem{question}[theorem]{Question}
\theoremstyle{remark}

\setlist[enumerate]{beginpenalty=10000}
\setlist[enumerate,1]{label=(\arabic*),topsep=4pt,itemsep=2pt,parsep=0pt,partopsep=0pt}
\AtBeginDocument{%
  \setlength{\abovedisplayskip}{6pt plus 2pt minus 2pt}%
  \setlength{\belowdisplayskip}{6pt plus 2pt minus 2pt}%
  \setlength{\abovedisplayshortskip}{2pt plus 1pt}%
  \setlength{\belowdisplayshortskip}{4pt plus 1pt minus 1pt}%
}
\numberwithin{equation}{section}
\title{Proof of the Antimagic Labeling Conjecture for Graphs and Digraphs of Large Order}
\author{Yuping Gao\thanks{School of Mathematics and Statistics, Lanzhou University, Lanzhou 730000, China.}\hspace{.5em}and Songling Shan\thanks{Department of Mathematics and Statistics, Auburn University, Auburn, AL 36849, USA. Partially supported by NSF grant DMS-2451895.}}
\date{December 16, 2026}
\definecolor{ofInk}{RGB}{35,39,43}
\definecolor{ofRed}{RGB}{177,48,58}
\definecolor{ofBlue}{RGB}{43,91,151}
\definecolor{ofRegionFill}{RGB}{244,247,250}
\definecolor{ofRegionBorder}{RGB}{151,165,179}
\definecolor{defColor}{RGB}{185,25,70}
\newcommand{\defn}[1]{\textcolor{defColor}{\textbf{#1}}}
\newcommand{\defq}[1]{{\color{defColor}\boldsymbol{#1}}}
\tikzset{
  of diagram/.style={x=1cm,y=1cm,font=\small,
    line cap=round,line join=round,
    every node/.style={text=ofInk,inner sep=2pt,outer sep=0pt}},
  of vertex/.style={circle,draw=none,fill=ofInk,
    inner sep=0pt,minimum size=3.6pt,outer sep=0pt,label distance=2pt},
  of open vertex/.style={circle,draw=ofInk,fill=white,line width=.6pt,
    inner sep=0pt,minimum size=4pt,outer sep=0pt,label distance=2pt},
  of edge/.style={draw=ofInk,line width=.8pt},
  of red/.style={of edge,draw=ofRed,line width=.95pt},
  of blue/.style={of edge,draw=ofBlue,line width=.95pt,
    dash pattern=on 3pt off 2pt},
  of gap/.style={preaction={draw=white,line width=3.4pt,solid}},
  of bundle/.style={of edge,line width=1.6pt},
  of region/.style={draw=ofRegionBorder,fill=ofRegionFill,
    line width=.55pt,rounded corners=3pt},
  of set/.style={draw=ofRegionBorder,fill=white,line width=.55pt,
    rounded corners=2pt,minimum width=.85cm,minimum height=.48cm},
  of panel/.style={font=\small,inner sep=0pt},
  of arrow/.style={of edge,line width=.65pt,
    -{Stealth[length=4.5pt,width=4pt]}}
}

\makeatletter
\renewcommand{\@maketitle}{%
  \begin{center}
    {\LARGE\@title\par}\vspace{.65em}
    {\normalsize\@author\par}\vspace{.5em}
    {\normalsize\@date\par}
  \end{center}\vspace{.3em}}
\makeatother
\begin{document}
\maketitle
\begin{abstract}
An antimagic labeling of a graph with $m$ edges is a bijection from its edge set to $\{1,\ldots,m\}$ such that the sums of the labels at the vertices are pairwise distinct. In 1990, Hartsfield and Ringel conjectured that every connected graph other than $K_2$ has an antimagic labeling. For a digraph, the sum at a vertex is the sum of the labels on its incoming arcs minus the sum of the labels on its outgoing arcs. Hefetz, M\"utze, and Schwartz conjectured that every connected graph has an orientation with an antimagic labeling, and they asked whether every orientation of a connected graph of order at least four has an antimagic labeling. In this paper, we give affirmative answers to all three problems for graphs of large order. More precisely, we prove that every connected graph and every connected digraph of order at least $10^{795}$ has an antimagic labeling, where the digraph may contain digons.
\end{abstract}


\begingroup\footnotesize
\pdfbookmark[1]{Contents}{papercontents}
\setlength{\columnsep}{1.5em}
\raggedcolumns
\begin{multicols}{2}[\section*{\normalsize Contents}]
\makeatletter
\renewcommand{\l@section}[2]{\addvspace{.35em}\@dottedtocline{1}{0em}{1.6em}{#1}{#2}}
\@starttoc{toc}
\makeatother
\end{multicols}
\endgroup
\clearpage

\section{Introduction}\label{sec:intro}

Let $G$ be a graph with $m$ edges. For a bijection $f\colon E(G)\to\{1,\ldots,m\}$, the \defn{vertex sum} of $v\in V(G)$ is $\defq{s_f(v)}=\sum_{e\ni v}f(e)$, the sum of the labels of the edges incident with $v$. If $s_f(u)\ne s_f(v)$ for every two distinct vertices $u$ and $v$ of $G$, then $f$ is an \defn{antimagic labeling} of $G$. A graph that has an antimagic labeling is \defn{antimagic}.

Hartsfield and Ringel introduced antimagic labelings in 1990 and proposed the following conjecture.

\begin{conjecture}[Hartsfield and Ringel~\cite{HR}]\label{conj:HR}
Every connected graph other than $K_2$ is antimagic.
\end{conjecture}

Alon, Kaplan, Lev, Roditty, and Yuster~\cite{AKLRY} proved that every graph of order $n$ whose minimum degree is at least a sufficiently large constant multiple of $\log n$ is antimagic. Eccles~\cite{E} proved that every graph of average degree at least $4182$ with no isolated edge and at most one isolated vertex is antimagic. Recently, Deng and Yu~\cite{DY} proved that every graph of minimum degree at least seven is antimagic, even when a prescribed real number is added to the sum at each vertex.

In their 2010 paper, Hefetz, M\"utze, and Schwartz~\cite{HMS} introduced antimagic labelings of digraphs. In this paper, a digraph has no loops, and for each ordered pair $(u,v)$ of distinct vertices it has at most one arc from $u$ to $v$. Thus a digraph may contain both arcs $uv$ and $vu$; we call such a pair of arcs a \defn{digon}. A digraph is \defn{connected} if its underlying graph is connected. Let $D$ be a digraph with $m$ arcs. For a bijection $f\colon A(D)\to\{1,\ldots,m\}$, the \defn{oriented vertex sum} of $v\in V(D)$ is
\[
 s_f(v)=\sum_{uv\in A(D)}f(uv)-\sum_{vu\in A(D)}f(vu).
\]
If these sums are pairwise distinct, then $f$ is an antimagic labeling of $D$, and $D$ is antimagic. An \defn{orientation} of a graph $G$ replaces each edge $uv$ by one of the arcs $uv$ and $vu$. An \defn{antimagic orientation} of $G$ is an orientation that has an antimagic labeling.

\Needspace{6\baselineskip}
Hefetz, M\"utze, and Schwartz proposed the following orientation form of Conjecture~\ref{conj:HR}.

\begin{conjecture}[Hefetz, M\"utze, and Schwartz {\cite[Conjecture~4.2]{HMS}}]\label{conj:HMS}
Every connected graph admits an antimagic orientation.
\end{conjecture}

Antimagic labelings of bipartite graphs give such orientations. Indeed, let $G$ be a bipartite graph with parts $X$ and $Y$ and no isolated vertices, and let $f$ be an antimagic labeling of $G$. Direct every edge from $X$ to $Y$. This replaces each sum on $X$ by its negative and leaves the sums on $Y$ unchanged. Since all the original sums are positive, $f$ is an antimagic labeling of this orientation.

Hefetz, M\"utze, and Schwartz~\cite{HMS} proved that every regular graph of odd degree admits an antimagic orientation. Li, Song, Wang, Yang, and Zhang~\cite{LSWYZ} obtained the same conclusion for all $2$-regular graphs and for connected regular graphs of even degree at least four. Yang~\cite{Yang} subsequently removed the connectedness assumption for even degrees at least four.

Shan and Yu~\cite{SY} proved Conjecture~\ref{conj:HMS} for biregular bipartite graphs of positive minimum degree. Shan~\cite{Sh} proved it for bipartite graphs with no vertex of degree zero or two and for all graphs of minimum degree at least $33$. Shan and Yu~\cite{SYF} proved that a forest with at most one isolated vertex admits an antimagic orientation if its vertices of degree different from two form an independent set. In particular, if $F$ is a forest with at most one isolated vertex, then every forest obtained by subdividing each edge of $F$ at least once admits an antimagic orientation. In recent preprints, Dhananjaya and Li~\cite[Corollary~3.2]{DL} proved the conjecture for graphs of radius two, and Al-Taweel~\cite{AT} proved it for graphs with a dominating clique.

\Needspace{6\baselineskip}
Hefetz, M\"utze, and Schwartz also asked the following question, in which the directions of all the edges are given.

\begin{question}[Hefetz, M\"utze, and Schwartz {\cite[Question~4.1]{HMS}}]\label{q:HMS}
Is every orientation of a connected graph of order at least four antimagic?
\end{question}

The restriction on the order is necessary, since the directed path and the directed cycle of order three are not antimagic. Indeed, on the path the sum at the middle vertex equals the sum at one of its ends, and on the cycle the three sums are $1,1,-2$ or $-1,-1,2$ in some order.

Hefetz, M\"utze, and Schwartz~\cite[Theorem~1.1]{HMS} proved that every orientation of a graph of order $n$ whose minimum degree is at least a sufficiently large constant multiple of $\log n$ is antimagic. They also answered Question~\ref{q:HMS} affirmatively for stars, wheels, and complete graphs of order at least four~\cite[Theorem~1.2]{HMS}, and they verified it by computer for all connected digraphs of order $n$ with $4\le n\le7$.

For digraphs with digons, Nalliah~\cite[Theorem~2.5]{Nalliah} used hooked Skolem sequences to find an antimagic labeling of the following digraph: replace each edge of a cycle of length $k$, where $k\equiv2$ or $3\pmod4$, by a digon, and join a new vertex to a vertex of the cycle by one arc.

\Needspace{8\baselineskip}
Our main result gives one order bound for the undirected problem and for the directed problem with prescribed directions.

\Needspace{6\baselineskip}
\begin{theorem}\label{thm:main}
Every connected graph and every connected digraph of order at least $10^{795}$ is antimagic.
\end{theorem}

Theorem~\ref{thm:main} confirms Conjecture~\ref{conj:HR} for graphs of order at least $10^{795}$. Since every orientation of a connected graph is a connected digraph, it also answers Question~\ref{q:HMS} affirmatively for graphs of order at least $10^{795}$, and hence confirms Conjecture~\ref{conj:HMS} for these graphs. The labeling may depend on the orientation. Theorem~\ref{thm:main} also allows digons, which cannot arise in an orientation of a graph. We do not expect the bound $10^{795}$ to be close to best possible, and we make no further attempt to optimize this lower bound on the number of vertices.

The connectedness assumption in Theorem~\ref{thm:main} cannot be omitted, for graphs or for digraphs. Two isolated vertices have the same sum, namely zero, and even without isolated vertices there are disconnected graphs and digraphs of arbitrarily large order that are not antimagic.

In a graph, the two vertices of a component isomorphic to $K_2$ have the same sum. Requiring each component to be antimagic does not suffice either. For example, the path $P_3$ of order three is antimagic, but the disjoint union $tP_3$ of $t$ copies of $P_3$ is not antimagic for any $t\ge2$. Indeed, consider a labeling of $tP_3$ with $1,\ldots,2t$. Each edge is incident with exactly one leaf, so the sums at the leaves are precisely $1,\ldots,2t$. In an antimagic labeling, each of the $t$ middle vertices must therefore have sum at least $2t+1$. Since each edge is also incident with exactly one middle vertex, the sum of these $t$ sums is $\sum_{i=1}^{2t}i=t(2t+1)$. Hence all $t$ middle vertices would have sum $2t+1$, which is impossible for $t\ge2$. More generally, let $G$ be a graph with no isolated vertices and no isolated edges. A theorem of Chavez, Le, Lin, Liu, and Shurman~\cite[Theorem~1]{CL} implies that the disjoint union of $G$ and $tP_3$ is antimagic only if $t\le7e(G)+1$, where $e(G)$ is the number of edges of $G$.

For the directed problem, let $D$ be the disjoint union of the directed path $x\to y\to z$ and $t\ge1$ components, each consisting of a single arc. Let $f\colon A(D)\to\{1,\ldots,t+2\}$ be a bijection, and let $a=f(xy)$ and $b=f(yz)$. Then $s_f(y)=a-b$. If $a>b$, then the arc labeled $a-b$ is different from $xy$, since $a-b<a$. Its head is incident with no other arc and hence has sum $a-b$. If $a<b$, then the arc labeled $b-a$ is different from $yz$, since $b-a<b$, and its tail has sum $-(b-a)=a-b$. In either case two vertices have the same sum.

The underlying graph of $D$ admits an antimagic orientation. Indeed, reverse $yz$, and label $xy$ and $zy$ with $t+1$ and $t+2$, respectively. The sums on the path are $-(t+1)$, $2t+3$ and $-(t+2)$, and the other components give the sums $\pm1,\ldots,\pm t$. Li et al.~\cite[Conjecture~3.4]{LSWYZ} proposed dropping connectedness from Conjecture~\ref{conj:HMS}. Since two isolated vertices have the same sum, one must at least exclude graphs with two or more isolated vertices.

\subsection[Three cases of Theorem~\ref*{thm:main}]{Three cases of Theorem~\ref{thm:main}}\label{subsec:cases}

We prove Theorem~\ref{thm:main} by dividing it into three cases according to the numbers of leaves and nonleaves. To define these numbers, we treat a digraph through its underlying multigraph, in which the two arcs of a digon give two parallel edges; thus we speak of the edges of a graph or a digraph, and we count parallel edges separately in degrees and edge counts.

Let $G$ be a connected graph or a connected digraph with $\defq{n}\ge3$ vertices and $\defq{m}$ edges. A \defn{leaf} is a vertex of degree one, and an edge incident with a leaf is a \defn{pendant edge}. Each pendant edge has exactly one end of degree one, since otherwise $G$ would be $K_2$. Let $\defq{H}$ be the subgraph induced by the nonleaves, call the edges of $H$ \defn{internal edges}, and write $\defq{e(H)}=|E(H)|$ for their number. Each of the $n-|V(H)|$ leaves lies on exactly one pendant edge, and each pendant edge has exactly one leaf, so $m=e(H)+n-|V(H)|$ and $G$ has $m-e(H)$ leaves. Every path in $G$ joining two nonleaves lies in $H$, since its internal vertices are nonleaves. Hence $H$ is connected, so $|V(H)|\le e(H)+1$ and $m\ge n-1$.

We say that $G$ has \defn{many leaves} if $m>1000e(H)$, and \defn{few leaves} otherwise. A graph with few leaves has \defn{few nonleaves} if $|V(H)|\le10^{-15}e(H)$, and \defn{many nonleaves} otherwise. This division reflects where most labels lie and how many sums can coincide. If $G$ has many leaves, most labels lie on pendant edges. If $G$ has few leaves, at least a thousandth of the labels lie on internal edges. Since distinct leaves have sums of different absolute values, every labeling gives at least $n-|V(H)|$ distinct sums, so with few nonleaves the number of equalities to be broken is small compared with $e(H)$.

Theorem~\ref{thm:main} is implied by the following three results, since a graph of order $n\ge10^{795}$ with few leaves has $e(H)\ge m/1000\ge(n-1)/1000>10^{790}$.

\Needspace{5\baselineskip}
\begin{theorem}\label{thm:many}
Every connected graph and every connected digraph of order at least $10^{795}$ with many leaves is antimagic.
\end{theorem}

\Needspace{6\baselineskip}
\begin{theorem}\label{thm:fewfew}
Let $G$ be a connected graph or a connected digraph of order at least three with $e(H)\ge 10^{790}$. If $G$ has few leaves and few nonleaves, that is, $m\le 1000e(H)$ and $|V(H)|\le10^{-15}e(H)$, then $G$ is antimagic.
\end{theorem}

\Needspace{6\baselineskip}
\begin{theorem}\label{thm:fewmany}
Let $G$ be a connected graph or a connected digraph of order at least three with $e(H)\ge 10^{790}$. If $G$ has few leaves and many nonleaves, that is, $m\le 1000e(H)$ and $|V(H)|>10^{-15}e(H)$, then $G$ is antimagic.
\end{theorem}

\subsection{Notation}\label{subsec:notation}

We now introduce the remaining conventions and notation used in the proofs. All graphs and digraphs considered here are finite, and a graph is simple unless otherwise stated. For integers $p$ and $q$, let $\defq{[p,q]}=\{i\in\mathbb Z:p\le i\le q\}$ and let $\defq{[q]}=[1,q]$. In particular, $[0]=\emptyset$. All logarithms are natural.

To treat both problems at once, we introduce the following notation. In the directed case, replace each arc by an edge and record its direction by signs at its ends. Denote the resulting multigraph by $G$; it has $n$ vertices and $m$ edges. The two arcs of a digon give two parallel edges, so at most two edges join any two vertices of $G$. For $v\in V(G)$ and $e\in E(G)$, let $\defq{\epsilon(v,e)}=0$ if $v$ is not incident with $e$. Otherwise, let $\epsilon(v,e)=1$ in the undirected case; in the directed case, let $\epsilon(v,e)=1$ if $v$ is the head of the arc $e$ and $\epsilon(v,e)=-1$ if $v$ is its tail. These signs remain fixed throughout the paper. A \defn{labeling} of $G$ is a bijection from $E(G)$ to $[m]$, and a \defn{partial labeling} is an injection from a subset of $E(G)$ to $[m]$. For a partial labeling $f$ and $v\in V(G)$ let $s_f(v)=\sum_{e\ni v}\epsilon(v,e)f(e)$, where the sum is over the labeled edges incident with $v$; for a labeling this is the vertex sum or the oriented vertex sum defined above. Thus $G$ is antimagic if and only if some labeling of $G$ gives pairwise distinct sums. We write $\defq{s(v)}$ for the sum at $v$ in the current labeling or partial labeling.

The leaves, pendant edges and internal edges of $G$, and the graph $H$, are those defined in Subsection~\ref{subsec:cases}, where the two arcs of a digon were also counted as two parallel edges. For $v\in V(H)$ let $\defq{\ell_v}=d_G(v)-d_H(v)$, the number of pendant edges incident with $v$.

\subsection{Organization of the remainder of the paper}

Section~\ref{sec:round} collects the preliminaries and the tools common to the cases with few leaves. Section~\ref{sec:reduce} proves Theorem~\ref{thm:many} for graphs with many leaves. Section~\ref{sec:heavy} proves Theorem~\ref{thm:fewfew} for graphs with few leaves and few nonleaves. Section~\ref{sec:pieces} proves Theorem~\ref{thm:fewmany} for graphs with few leaves and many nonleaves: Subsection~\ref{subsec:structure} chooses the free edges and the exchange edges and constructs a labeling with few repeated sums and many possible interchanges, and Subsection~\ref{sec:finish} completes the labeling by breaking the remaining equalities.

\section{Preliminaries and tools}\label{sec:round}

This section collects the tools that we use for graphs with few leaves in Sections~\ref{sec:heavy} and~\ref{sec:pieces}: a lemma for breaking equalities between sums one at a time, a concentration inequality, a random matching in a hypergraph, and an assignment of intervals of labels to the edges. Each tool applies to graphs and digraphs alike, through the signs $\epsilon(v,e)$. Throughout Sections~\ref{sec:round}--\ref{sec:pieces}, let $G$, $H$, $n$ and $m$ be as in Subsection~\ref{subsec:notation}, with $G$ connected and $n\ge3$.

\subsection{Breaking equalities one at a time}\label{subsec:progress}

For a labeling $f$ of $G$, let $\defq{S_f}=\{s_f(v):v\in V(G)\}$ and $\defq{d(f)}=n-|S_f|$. Thus $f$ is antimagic if and only if $d(f)=0$. Sections~\ref{sec:heavy} and~\ref{sec:pieces} make the sums distinct by breaking the equalities between sums one at a time. The following lemma gives an internal edge with which to break an equality, and it shows that each such step decreases $d(f)$. We say that a change of labels creates a \defn{new equality} if two vertices with different sums before the change have equal sums after it.

\Needspace{6\baselineskip}
\begin{lemma}\label{lem:progress}
Let $f$ be a labeling of $G$, and suppose that $H$ has at least three vertices.
\begin{enumerate}
\item If $x$ and $y$ are distinct vertices with $s_f(x)=s_f(y)$, then some internal edge is incident with exactly one of $x$ and $y$.
\item If a permutation of labels makes the sums at two vertices with equal sums different and creates no new equality, then it decreases $d(f)$.
\end{enumerate}
\end{lemma}

\begin{proof}
For (1), distinct leaves have sums of different absolute values, since their labels are distinct, so $x$ and $y$ are not both leaves. By symmetry we may assume that $x$ is a nonleaf. If $y$ is a leaf, then any internal edge at $x$ is not incident with $y$; such an edge exists since $H$ is connected and has at least two vertices. Suppose that $y$ is also a nonleaf. If every internal edge incident with $x$ or $y$ joined $x$ and $y$, then no internal edge would join $\{x,y\}$ to the other vertices of $H$. This is impossible, since $H$ is connected and has at least three vertices.

For (2), consider the partition of $V(G)$ into classes of vertices with equal sums. Since no new equality arises, each class after the change lies in a class before it, and the two vertices in the hypothesis lie in different classes after the change. Hence the number of classes, which is $|S_f|$, increases, and $d(f)$ decreases.
\end{proof}

\subsection{A concentration inequality}

We use the following bounded differences inequality repeatedly to show that quantities depending on random labels are close to their expected values. Let $Z$ be a real function of finitely many mutually independent trials and uniform random permutations. Expose the outcome one trial or one entry of a permutation at a time. Suppose that, at step $i$, changing the outcome of the trial, or transposing two unexposed entries of the permutation, changes $Z$ by at most $b_i$, and let $\nu=\sum_ib_i^2>0$. Then for every $t>0$,
\begin{equation}\label{eq:tail}
 \mathbb P(|Z-\mathbb EZ|\ge t)\le 2\exp\left(-\frac{t^2}{2\nu}\right).
\end{equation}
To prove this, let $\xi_i$ be the change in the conditional expectation of $Z$ at step $i$. Then $\xi_i$ has conditional mean zero, and $|\xi_i|\le b_i$, since the conditional expectations of $Z$ for any two outcomes at step $i$ differ by at most $b_i$. For a permutation this holds because transposing the two proposed entries maps the completions of one proposed value bijectively onto those of the other. By convexity, for $\eta>0$ the conditional expectation of $\exp(\eta\xi_i)$ is at most $\cosh(\eta b_i)\le\exp(\eta^2b_i^2/2)$. Multiplying these bounds by successive conditioning gives $\mathbb E\exp(\eta(Z-\mathbb EZ))\le\exp(\eta^2\nu/2)$, and Markov's inequality with $\eta=t/\nu$ gives $\mathbb P(Z-\mathbb EZ\ge t)\le\exp(-t^2/(2\nu))$. Applying the same argument to $-Z$ gives \eqref{eq:tail}.

\subsection{A matching with prescribed estimates}

In Section~\ref{sec:pieces} we label many small sets of internal edges at the same time. Two choices for different sets are in conflict if they use a common label or give the same sum to two vertices. We therefore represent each choice for a set by a hyperedge whose vertices are the set, the labels used and the resulting sums, so that a matching in this hypergraph gives compatible choices. Lemma~\ref{lem:round} gives a random matching for which prescribed weighted counts, such as the number of labeled edges and the number of possible interchanges, are close to their expected values, and which contains two given disjoint hyperedges with probability at most twice the product of their weights.

We first introduce the terminology for hypergraphs. A \defn{hypergraph} $\mathcal H$ consists of a finite set $V(\mathcal H)$ of vertices and a finite set $E(\mathcal H)$ of \defn{hyperedges}, each of which is a nonempty subset of $V(\mathcal H)$; different hyperedges may have the same vertex set. A graph, possibly with parallel edges, is thus a hypergraph in which every hyperedge has exactly two vertices, and as for graphs we denote hyperedges by $e$ and $e'$. A \defn{matching} in $\mathcal H$ is a set of pairwise disjoint hyperedges; for a graph this is the usual notion. For a nonnegative weight function $w$ on $E(\mathcal H)$ and a nonempty set $A\subseteq V(\mathcal H)$, the \defn{weighted degree} of $A$ is $\defq{d_w(A)}=\sum_{e\supseteq A}w(e)$, where the sum is over the hyperedges $e$ containing $A$. Write $\defq{d_w(u)}$ for $d_w(\{u\})$ and $\defq{d_w(u,v)}$ for the \defn{weighted codegree} $d_w(\{u,v\})$ when $u\ne v$. For a function $h$ on $E(\mathcal H)$, write $\defq{\langle w,h\rangle}=\sum_{e\in E(\mathcal H)}w(e)h(e)$, and for a set $\mathcal M$ of hyperedges write $\defq{h(\mathcal M)}=\sum_{e\in\mathcal M}h(e)$.

Ehard, Glock, and Joos~\cite[Theorem~1.3]{EGJ} obtained a pseudorandom matching theorem for uniform hypergraphs. We need a version with an explicit threshold for hyperedges of different sizes, so we give a direct argument. We build the matching in rounds and choose at most one hyperedge in each round, so that no two chosen hyperedges conflict. We control each weighted degree by bounding the expectation of a high power of it. In expanding such a power, we consider a list of hyperedges containing a fixed vertex. Let $S$ consist of this vertex and the vertices of the earlier hyperedges of the list. The next hyperedge $e$ of the list then costs a factor of at most $10^{96(|e\cap S|-1)}$, that is, at most $10^{96}$ for each vertex of $e\cap S$ beyond the first. This explains the same factor in the lemma below. In Section~\ref{sec:pieces} its first conclusion will count the possible interchanges and the edges left unlabeled, and its second conclusion will bound the probability that two interchanges give the same sum.

\Needspace{6\baselineskip}
\begin{lemma}\label{lem:round}
Let $N\ge10^{790}$, and let $\mathcal H$ be a hypergraph on at most $N^{10}$ vertices with $|e|\le10^{97}$ for every $e\in E(\mathcal H)$. Suppose that the nonnegative weights $w$ on $E(\mathcal H)$ satisfy $d_w(u)\le1$ for every vertex $u$ and
\begin{equation}\label{eq:overlap}
 \sum_{e\supseteq\{u,v\}}w(e)\,10^{96(|e\cap S|-1)}\le N^{-0.52}
 \qquad(u,v\in S\subseteq V(\mathcal H),\ u\ne v,\ |S|\le N^{0.252}).
\end{equation}
Let $\mathcal F$ be a family of at most $N^{10}$ nonnegative functions on $E(\mathcal H)$ containing a function $h_{\rm max}$ with $h\le h_{\rm max}\le10^{97}$ for every $h\in\mathcal F$ and $\langle w,h_{\rm max}\rangle\le N$. Then there is a random matching $\mathcal M$ of $\mathcal H$ such that, with probability at least $0.9$,
\begin{equation}\label{eq:single}
 \big|h(\mathcal M)-\langle w,h\rangle\big|\le 10^{-93}N\qquad(h\in\mathcal F),
\end{equation}
and such that, for any two disjoint hyperedges $e$ and $e'$ of $\mathcal H$,
\begin{equation}\label{eq:double}
 \mathbb P(e,e'\in\mathcal M)\le 2w(e)w(e').
\end{equation}
\end{lemma}

\begin{proof}
We build $\mathcal M$ by a random process with at most $T$ rounds, defined below, which stops early if some weighted degree or codegree becomes too large. We first show that stopping is unlikely, then bound the probability that several prescribed hyperedges all belong to $\mathcal M$, which gives \eqref{eq:double}, and finally deduce \eqref{eq:single}. Set $\theta=N^{-20}$, $\gamma=\theta/(1+10^{-95})$, $T=\lceil95\theta^{-1}\log 10\rceil$ and $k=\lfloor N^{0.129}\rfloor$. We will use
\begin{equation}\label{eq:room}
 T\theta<220,\qquad 10^{-96}<(1-\theta)^T\le10^{-95},\qquad 10^{97}k\le N^{0.252},\qquad 10^{-95}k>2000\log N.
\end{equation}
The first two bounds follow from $-\theta/(1-\theta)\le\log(1-\theta)\le-\theta$. The third holds since $N^{0.123}\ge10^{97}$. For the last, $(N^{0.129}-1)/\log N$ is increasing for $N\ge10^{790}$.

\smallskip\noindent\emph{Choosing the matching.}
Initially $\mathcal M=\emptyset$ and all vertices are present. At the start of round $i$, where $0\le i<T$, give each hyperedge $e$ whose vertices are all present the weight $w_i(e)=w(e)(1-\theta)^{-i(|e|-1)}$, and give every other hyperedge weight zero. Each present vertex will be deleted with probability $\theta$ in each round, so $e$ stays present for $i$ rounds with probability close to $(1-\theta)^{i|e|}$. Thus $e$ is chosen in round $i$ with probability close to $\gamma w(e)(1-\theta)^i$, and these probabilities sum over all rounds to nearly $w(e)$. The \defn{stopping bounds} are $d_{w_i}(u)\le1+10^{-95}$ for every vertex $u$ and $d_{w_i}(u,v)\le N^{-0.51}$ for any two distinct vertices $u,v$. If one of them fails at the start of a round, we stop: neither this round nor any later round is performed, and we set the weights $w_j$ of all these rounds to zero. By the hypotheses, no stopping bound fails at the start.

In each round that is performed we make a single random choice. With probability $\gamma w_i(e)$ we add the hyperedge $e$ to $\mathcal M$ and delete its vertices, and with probability $\theta-\gamma d_{w_i}(u)$ we delete the present vertex $u$ alone. These probabilities are nonnegative, since $d_{w_i}(u)\le1+10^{-95}$. For each present vertex, the choices that delete it have total probability exactly $\theta$. Hence the total probability of all these choices is at most $\theta N^{10}<1$, and with the remaining probability we do nothing. The chosen hyperedges form a matching, since their vertices are deleted.

Condition on the history at the start of a round $i$ that is performed. For a set $A$ of present vertices with $|A|\le10^{97}k$, let $p_i(A)$ be the probability that all vertices of $A$ remain present after round $i$. Two distinct vertices are deleted in the same round only if a hyperedge containing both is chosen, which has probability at most $\gamma N^{-0.51}$. By the first two terms of inclusion--exclusion,
\begin{equation}\label{eq:survive}
 1-|A|\theta\le p_i(A)\le 1-|A|\theta+\binom{|A|}2\gamma N^{-0.51}\le(1-\theta)^{|A|}\exp(2\theta N^{-0.006}),
\end{equation}
since $|A|^2\le N^{0.504}$ by \eqref{eq:room} and $(1-\theta)^{|A|}>1/2$. The product of the exponential factors over all rounds is at most $\exp(440N^{-0.006})<1.1$.

\smallskip\noindent\emph{Bounding the probability of stopping.}
We bound the expectation of a high power of each weighted degree and codegree and apply Markov's inequality. Fix a set $A$ of one or two vertices. Expand $d_{w_i}(A)^k$ over ordered lists $e_1,\ldots,e_k$ of hyperedges containing $A$, with repetitions allowed. Let $S_0=\emptyset$ and $S_j=e_1\cup\cdots\cup e_j$ for $j\in[k]$. The term of a list is nonzero only if the first $i$ rounds have been performed and $S_k$ is still present. By \eqref{eq:survive}, this has probability at most $1.1(1-\theta)^{i|S_k|}$. Since $|S_k|=\sum_{j=1}^k(|e_j|-|e_j\cap S_{j-1}|)$, we obtain
\[
 \mathbb E\,d_{w_i}(A)^k\le1.1\sum_{e_1,\ldots,e_k}\prod_{j=1}^k w(e_j)(1-\theta)^{i(1-|e_j\cap S_{j-1}|)}.
\]
Fix the first $j-1$ hyperedges of a list and let $S=S_{j-1}\cup A$, so that $|S|\le10^{97}k\le N^{0.252}$. We sum the $j$th factor over the choices of $e_j$. If $|A|=2$, this sum is at most $N^{-0.52}$ by \eqref{eq:overlap}, since $(1-\theta)^{-i}<10^{96}$ by \eqref{eq:room}. If $A=\{u\}$, the hyperedges meeting $S$ only in $u$ contribute at most $d_w(u)\le1$, and applying \eqref{eq:overlap} to $u$ and each other vertex of $S$ bounds the remaining contribution by $|S|N^{-0.52}\le N^{-0.268}$.

Summing successively from $j=k$ down to $j=1$, we find that the moment is at most $1.1N^{-0.52k}$ if $|A|=2$ and at most $1.1(1+N^{-0.268})^k$ if $|A|=1$. By Markov's inequality, the probability that the corresponding stopping bound fails in round $i$ is at most $1.1\exp(-10^{-95}k/2)$ in either case. There are at most $2TN^{20}$ such tests, so by \eqref{eq:room} the probability of stopping is less than $N^{-100}$.

\smallskip\noindent\emph{Prescribing hyperedges of the matching.}
Let $\mathcal Q$ be a set of at most $k$ pairwise disjoint hyperedges. We show that
\begin{equation}\label{eq:joint}
 \mathbb P(\mathcal Q\subseteq\mathcal M)\le2\prod_{e\in\mathcal Q}w(e).
\end{equation}
Fix distinct rounds $i_e$, $e\in\mathcal Q$, and consider the event that each $e\in\mathcal Q$ is chosen in round $i_e$. In each round $i$, all vertices of $A_i=\bigcup_{e\in\mathcal Q,\,i_e>i}e$ must remain present. Since the hyperedges of $\mathcal Q$ are disjoint, $\sum_i|A_i|=\sum_{e\in\mathcal Q}i_e|e|$. Apply \eqref{eq:survive} to $A_i$ in every round $i$ before the last prescribed round, except in the prescribed rounds themselves. In a prescribed round, use only the probability $\gamma w_i(e)$ of the prescribed choice; this omits at most $k$ terms $|A_i|\le10^{97}k$ from the exponent of $1-\theta$. Hence the probability of the prescribed choices is at most
\[
 1.1(1-\theta)^{-10^{97}k^2}\prod_{e\in\mathcal Q}(1-\theta)^{i_e|e|}\gamma w(e)(1-\theta)^{-i_e(|e|-1)}
 \le2\prod_{e\in\mathcal Q}\gamma(1-\theta)^{i_e}w(e),
\]
since $10^{97}k^2\theta<1/10$. Summing over the prescribed rounds and using $\gamma\sum_{i<T}(1-\theta)^i\le1$ proves \eqref{eq:joint}. Taking $\mathcal Q=\{e,e'\}$ gives \eqref{eq:double}.

\smallskip\noindent\emph{Counting the chosen hyperedges.}
We prove the upper bounds in \eqref{eq:single} by a moment argument based on \eqref{eq:joint}, and the lower bounds by following the expected weighted sums through the rounds. Let $0\le h\le h_{\rm max}$, and sum $\prod_{j=1}^kh(e_j)$ over all ordered lists of $k$ distinct hyperedges of $\mathcal M$. By \eqref{eq:joint}, the expectation of this sum is at most $2\langle w,h\rangle^k$. If $h(\mathcal M)>\langle w,h\rangle+10^{-95}N$, then the sum is at least $(\langle w,h\rangle+10^{-95}N/2)^k$, since at each step the hyperedges already in the list have total value of $h$ at most $10^{97}k<10^{-95}N/2$. By Markov's inequality and $\langle w,h\rangle\le N$,
\begin{equation}\label{eq:upper-count}
 \mathbb P\big(h(\mathcal M)>\langle w,h\rangle+10^{-95}N\big)\le2(1+10^{-95}/2)^{-k}<N^{-100}.
\end{equation}

For the lower bounds it suffices to estimate $h_{\rm max}(\mathcal M)$, since \eqref{eq:upper-count} applies to $h_{\rm max}-h$. Let $\omega_i=\langle w_i,h_{\rm max}\rangle$ if round $i$ is performed, and let $\omega_i=0$ otherwise. Condition on the history at the start of a round $i$ that is performed. By \eqref{eq:survive}, a present hyperedge of size $a$ remains present with probability at least $1-a\theta$, and then its weight is multiplied by $(1-\theta)^{-(a-1)}$. Since $(1-\theta)^a\le1-a\theta+\binom a2\theta^2$ and $a\le10^{97}$, its expected weight after the round is at least $1-\theta-2\cdot10^{194}\theta^2$ times its current weight. Before the stopping test of the next round, the weighted sum of $h_{\rm max}$ is at most $4\cdot10^{97}N^{10}$, since one round multiplies each weight by at most $(1-\theta)^{-10^{97}}<2$, so every weighted degree is then at most $2(1+10^{-95})$. Losing this sum if we stop gives, for $i+1<T$,
\[
 \mathbb E\,\omega_{i+1}\ge(1-\theta)\mathbb E\,\omega_i-4\cdot10^{97}N^{10}\big(2\cdot10^{194}\theta^2+N^{-100}\big)\ge(1-\theta)\mathbb E\,\omega_i-N^{-28}.
\]
Since $TN^{-28}<1$, we have $\mathbb E\,\omega_i\ge(1-\theta)^i\langle w,h_{\rm max}\rangle-1$. The hyperedge $e$ is chosen in round $i$ with probability $\gamma\,\mathbb E\,w_i(e)$, so summing over the rounds gives
\[
 \mathbb E\,h_{\rm max}(\mathcal M)=\gamma\sum_{i<T}\mathbb E\,\omega_i
 \ge\frac{1-(1-\theta)^T}{1+10^{-95}}\langle w,h_{\rm max}\rangle-220
 \ge\langle w,h_{\rm max}\rangle-3\cdot10^{-95}N.
\]
Let $Z=h_{\rm max}(\mathcal M)-\langle w,h_{\rm max}\rangle$, and write $Z^+=\max\{Z,0\}$. Since $h_{\rm max}(\mathcal M)\le10^{97}N^{10}$, \eqref{eq:upper-count} gives $\mathbb E Z^+\le2\cdot10^{-95}N$. Thus $\mathbb E(-Z)^+=\mathbb EZ^+-\mathbb EZ\le5\cdot10^{-95}N$, and by Markov's inequality $h_{\rm max}(\mathcal M)\ge\langle w,h_{\rm max}\rangle-8\cdot10^{-94}N$ except with probability at most $1/16$. Apply \eqref{eq:upper-count} to $h$ and to $h_{\rm max}-h$ for every $h\in\mathcal F$. Since $h(\mathcal M)=h_{\rm max}(\mathcal M)-(h_{\rm max}-h)(\mathcal M)$ and $1/16+2N^{10}N^{-100}<0.1$, this gives \eqref{eq:single}.
\end{proof}

\subsection{Choosing intervals of labels}\label{subsec:intervals}

In Sections~\ref{sec:heavy} and~\ref{sec:pieces} we choose labels at random, and we need to control the resulting sums. At vertices of large degree we want to avoid cancellation between positive and negative terms. At the nonleaves, particularly those of degree two, we want to limit the probability of any given sum. For this purpose we assign an index in $[10^5]$ to each edge and restrict the label of each edge to an interval determined by its index. If $m_j$ edges have index $j$, the interval $\defq{I_j}$ consists of the next $m_j$ labels in $[m]$ after the intervals $I_1,\ldots,I_{j-1}$. Each edge of index $j$ will receive a label in $I_j$; we say that a labeling \defn{respects the intervals} if every edge of index $j$ receives a label in $I_j$ for every $j\in[10^5]$. The lemma below also ensures that every interval contains many edges of a prescribed set $F$ of internal edges; in Section~\ref{sec:pieces}, $F$ will be the set of edges whose labels are redistributed among themselves.

\Needspace{6\baselineskip}
\begin{lemma}\label{lem:indices}
Suppose that $e(H)\ge 10^{790}$ and $m\le 1000e(H)$, and let $F\subseteq E(H)$. Then there is an assignment of an index in $[10^5]$ to each edge of $G$ with the following properties.
\begin{enumerate}[label=\textup{(\alph*)}]
\item For $j\in[10^5]$ let $m_j$ and $k_j$ count the edges of index $j$ in $E(G)$ and in $F$, respectively. Then $|m_j-m/10^5|\le e(H)^{2/3}$, the number of internal edges of index $j$ differs from $e(H)/10^5$ by at most $10^{-8}e(H)+e(H)^{2/3}$, and $k_j\ge0.999|F|/10^5-e(H)^{2/3}$. In particular, more than $0.998e(H)m_j/m$ of the edges of index $j$ are internal.
\item If each edge independently receives a uniform label in its interval, then for every integer $s$,
\begin{equation}\label{eq:pilot}
 \sum_{v\in V(H)}\mathbb P(s(v)=s)\le0.95e(H)/m .
\end{equation}
\item There is a set $V_0\subseteq V(H)$ with $\sum_{v\in V_0}d_G(v)\le10^{-20}e(H)$ such that for every labeling that respects the intervals,
\begin{equation}\label{eq:large-abs}
 |s(v)|\ge10^{-5}d_G(v)m
 \qquad(v\in V(H)\setminus V_0,\ d_G(v)\ge2\cdot10^{13}).
\end{equation}
\end{enumerate}
\end{lemma}

\begin{proof}
We choose the indices at random and verify (a)--(c). Biases toward the upper or the lower half of $[10^5]$ give (c), correlated indices for some pairs of incident edges give (b), and (a) follows from concentration.

For (c) we will bias the index of each edge $e$ toward the upper or the lower half of $[10^5]$, by an amount $\lambda_e$. We first choose these biases so that the expected sum at every vertex has large absolute value. For $e\in E(G)$ let $\boldsymbol\epsilon_e=(\epsilon(v,e):v\in V(G))$ be its vector of signs, and let $\bar{\boldsymbol\epsilon}=m^{-1}\sum_e\boldsymbol\epsilon_e$. We choose numbers $\lambda_e\in[-10^{-3},10^{-3}]$ with $\sum_e\lambda_e=0$ such that
\begin{equation}\label{eq:bias}
 \left|\sum_{e\ni v}\epsilon(v,e)(1/2+\lambda_e/4)\right|\ge4\cdot10^{-5}d_G(v)
 \quad(v\in V(G)).
\end{equation}
Let $\boldsymbol\beta=\frac12\sum_e\boldsymbol\epsilon_e$, so that $\beta_v=\frac12\sum_{e\ni v}\epsilon(v,e)$, and let $\Lambda=\frac{1}{16000}\sum_e(\boldsymbol\epsilon_e-\bar{\boldsymbol\epsilon})(\boldsymbol\epsilon_e-\bar{\boldsymbol\epsilon})^\top$. Choose $\boldsymbol\sigma\in\{-1,1\}^{V(G)}$ maximizing $\boldsymbol\beta^\top\boldsymbol\sigma+\boldsymbol\sigma^\top\Lambda\boldsymbol\sigma/2$. Reversing $\sigma_v$ does not increase this quantity, which gives $\sigma_v(\boldsymbol\beta+\Lambda\boldsymbol\sigma)_v\ge\Lambda_{vv}$. Set $\lambda_e=(\boldsymbol\epsilon_e-\bar{\boldsymbol\epsilon})^\top\boldsymbol\sigma/4000$. Each $\boldsymbol\epsilon_e$ has exactly two nonzero entries, each in $\{-1,1\}$, so the absolute values of the entries of $\bar{\boldsymbol\epsilon}$ sum to at most two and $|(\boldsymbol\epsilon_e-\bar{\boldsymbol\epsilon})^\top\boldsymbol\sigma|\le4$. Hence $|\lambda_e|\le10^{-3}$, and $\sum_e\lambda_e=0$ since $\sum_e(\boldsymbol\epsilon_e-\bar{\boldsymbol\epsilon})=\mathbf 0$. For the same reason $(\Lambda\boldsymbol\sigma)_v=\frac14\sum_{e\ni v}\epsilon(v,e)\lambda_e$, so the expression inside the absolute value in \eqref{eq:bias} is $(\boldsymbol\beta+\Lambda\boldsymbol\sigma)_v$. If $|\beta_v|\le d_G(v)/4$, then, since $d_G(v)\le m$,
\[
 |(\boldsymbol\beta+\Lambda\boldsymbol\sigma)_v|\ge\Lambda_{vv}=\frac{1}{16000}\left(d_G(v)-4\beta_v^2/m\right)\ge 3d_G(v)/64000.
\]
Otherwise $|\beta_v|>d_G(v)/4$. Since $\sum_e|(\boldsymbol\epsilon_e-\bar{\boldsymbol\epsilon})_v|\le d_G(v)+2|\beta_v|\le2d_G(v)$, we have $|(\Lambda\boldsymbol\sigma)_v|\le d_G(v)/2000$, and hence $|(\boldsymbol\beta+\Lambda\boldsymbol\sigma)_v|\ge d_G(v)/5$. This proves \eqref{eq:bias}.

We now choose the indices at random. Let $\psi(j)=-1$ for $j\le10^5/2$ and $\psi(j)=1$ otherwise. Give edge $e$ index $j$ with probability $(1+\lambda_e\psi(j))/10^5$. With independent indices, a vertex of degree two would have each sum with probability up to about $1/m$. If almost all of the $|V(H)|\le e(H)+1$ nonleaves have degree two, summing over them would give a bound close to $e(H)/m$ instead of \eqref{eq:pilot}. We therefore correlate the choices for some pairs of incident edges. Choose a maximal family of pairs of incident edges, with a designated common end of the two edges in each pair, called its \defn{pivot}, such that no edge belongs to two pairs and the pivots are distinct. At least $|V(H)|/3$ nonleaves are pivots. Indeed, by maximality, a nonleaf that is not a pivot is incident with at most one edge outside the pairs, and hence with an edge of a pair, since its degree is at least two. Each pair has at most two ends other than its pivot, so there are at most twice as many nonleaves that are not pivots as there are pivots.

For edges $e,e'$ paired at $v$, give them indices $i,j$ with probability
\[
 \frac{1+\lambda_e\psi(i)+\lambda_{e'}\psi(j)
 +\epsilon(v,e)\epsilon(v,e')\psi(i)\psi(j)/3}{10^{10}}.
\]
These probabilities are positive, and summing over $j$ or over $i$ gives the probabilities $(1+\lambda_e\psi(i))/10^5$ and $(1+\lambda_{e'}\psi(j))/10^5$ above, since $\sum_j\psi(j)=0$. Use independent trials for different pairs and for the remaining single edges. Each count in (a) changes by at most two in a trial. Since $\mathbb E m_j=m/10^5$ and all marginal probabilities are between $0.999/10^5$ and $1.001/10^5$, \eqref{eq:tail} with $\nu=4m$ and $t=e(H)^{2/3}$ gives (a) for all $j$ except with probability less than $1/100$.

For (b) first use equal intervals $I_j^0$ of length $\lceil m/10^5\rceil$ partitioning $[m']$, where $m'=10^5\lceil m/10^5\rceil$. Given the indices, let $p_v(s)$ be the probability of sum $s$ at $v$ for independent uniform choices in these intervals. Averaging over the indices, a single label takes each value with probability at most $1.001/m'$. We show that the contribution of a pair to the sum at its pivot takes each value with probability at most $0.7/m'$.

Replace each label $a$ with negative sign at the pivot by $m'+1-a$. Up to translation and sign, this turns the contribution of the pair into the sum of its two labels, and moves each replaced label to the other half of $[m']$. After the replacement, the term with the factor $1/3$ in the joint distribution is positive exactly when the two labels lie in the same half. Hence an ordered pair of labels has probability at most $(4/3+0.002)/(m')^2$ if both labels lie in the same half, and at most $(2/3+0.002)/(m')^2$ otherwise. For a fixed integer $r$, let $q$ be the number of ordered pairs of labels with sum $r$, and $q_0$ the number of these with both labels in the same half. Then $q+q_0\le m'$. Indeed, for $2\le r\le m'+1$ we have $q=r-1$, and both labels of a pair counted by $q_0$ lie in $[m'/2]$, so the first lies in $[r-m'/2,m'/2]$ and $q_0\le m'+1-r$. For $r>m'+1$, reflecting both labels by $a\mapsto m'+1-a$ gives a bijection with the pairs of sum $2m'+2-r$ that preserves the halves. Therefore the probability is at most
\[
 \frac{(2/3)(q+q_0)+0.002q}{(m')^2}<\frac{0.7}{m'}.
\]
If the two edges of a pair also have a common end other than the pivot, they form a digon, and the sum at that end has the same bound. Adding an independent summand cannot increase the largest probability of a single value. At least $|V(H)|/3$ nonleaves are pivots, and at every other nonleaf the bound $1.001/m'$ applies. Since $m'\ge m$ and $|V(H)|\le e(H)+1$, it follows that
\[
 \sum_{v\in V(H)}\mathbb E p_v(s)\le\frac{|V(H)|}3\cdot\frac{0.7}m+\frac{2|V(H)|}3\cdot\frac{1.001}{m}\le\frac{0.901|V(H)|}{m}<\frac{0.91e(H)}m.
\]

We next show that the sum of the $p_v(s)$ is close to its expectation. For fixed $s$, changing one trial affects at most four vertices. At each such vertex $p_v(s)\le10^5/m$ by conditioning on all but one label. Apply \eqref{eq:tail} with $\nu=1.6\cdot10^{11}/m$ and $t=0.01e(H)/m$. Except with probability less than $1/100$, the sum of the $p_v(s)$ is at most $0.92e(H)/m$ for every $|s|\le m m'$. It remains to replace the intervals $I_j^0$ by the intervals $I_j$. Under (a) corresponding endpoints of $I_j^0$ and $I_j$ differ by at most $2\cdot10^5e(H)^{2/3}$. Thus the sum of the absolute differences of the two uniform probability functions is at most $2\cdot10^{11}e(H)^{-1/3}$. At each nonleaf, replace the uniform distributions on the intervals $I_j^0$ by those on the intervals $I_j$ one incident edge at a time. The sum on the other incident edges takes each value with probability at most $2\cdot10^5/m$, so the change at $s$ is at most $4\cdot10^{16}e(H)^{-1/3}/m$ per incidence. The total change is at most $8\cdot10^{16}e(H)^{-1/3}<0.03e(H)/m$, proving (b).

For (c) temporarily replace every label of index $j$ by $m(j-1/2)/10^5$. The expected value on $e$ is $m(1/2+\lambda_e/4)$, since the means of these numbers over $j\le10^5/2$ and over $j>10^5/2$ are $m/4$ and $3m/4$. Let $v$ be a vertex with $d_G(v)\ge2\cdot10^{13}$. By \eqref{eq:bias} the expected sum at $v$ has absolute value at least $4\cdot10^{-5}d_G(v)m$. The sum at $v$ depends on at most $d_G(v)$ trials, each of which changes it by at most $2m$. By \eqref{eq:tail} with $t=10^{-5}d_G(v)m$ and $\nu=4d_G(v)m^2$, the probability of a deviation of at least $t$ is at most $2\exp(-120)$. Hence the expected degree sum of the vertices at which such a deviation occurs is at most $4m\exp(-120)$. By Markov's inequality it is at most $10^{-20}e(H)$ except with probability less than $1/100$. Under (a) each label in $I_j$ differs from $m(j-1/2)/10^5$ by at most $m/10^5+10^5e(H)^{2/3}\le2\cdot10^{-5}m$. This gives (c) and completes the proof.
\end{proof}

\section[Proof of Theorem~\ref*{thm:many}]{Proof of Theorem~\ref{thm:many}}\label{sec:reduce}

In this section we prove Theorem~\ref{thm:many}, the case of many leaves; for example, a star has many leaves and no internal edge. Throughout this section $G$ has many leaves, that is, $m>1000e(H)$.

\smallskip\noindent\emph{Outline of the proof.} Most pendant edges are incident with vertices that have many more pendant edges than internal edges. Lemma~\ref{lem:lots} completes a partial labeling in which almost all pendant edges at these vertices are unlabeled, provided that the sums at the other nonleaves are pairwise distinct and cannot occur at a leaf. The unlabeled pendant edges give these vertices sums of large absolute value, and interchanges among them distinguish these sums. We then construct the partial labeling in three cases. If $e(H)=0$, then $G$ is a star and Lemma~\ref{lem:lots} applies to the empty partial labeling. If $e(H)\ge 10^{790}$, we obtain it from Theorems~\ref{thm:fewfew} and~\ref{thm:fewmany}, applied to a graph with the same internal edges and fewer pendant edges, by multiplying its labels by a common factor; these theorems are proved in Sections~\ref{sec:heavy} and~\ref{sec:pieces} without using Theorem~\ref{thm:many}. If $1\le e(H)<10^{790}$, we label the internal edges and the pendant edges at the other nonleaves directly, using a spanning forest of $H$ (Claim~\ref{cl:integer}).

We first show how to complete a partial labeling as described in the outline. For this we need two conditions on the sum at each vertex $v$ of $H$ with few pendant edges: it must differ from the other sums already determined, and no unused label may give this sum to a leaf.

\Needspace{6\baselineskip}
\begin{lemma}\label{lem:lots}
Suppose that $m>1000\max\{e(H),1\}$, and let
\[
 U=\{v\in V(H):\ell_v\ge20(d_H(v)+1)\}.
\]
Let $f$ be a partial labeling of $G$ that satisfies the following conditions.
\begin{enumerate}[label=\textup{(\roman*)}]
\item At least $0.92m$ edges are unlabeled, every unlabeled edge is a pendant edge incident with a vertex of $U$, and for each $v\in U$ at most $\ell_v/12$ pendant edges at $v$ are labeled.
\item The sums at the vertices of $V(H)\setminus U$ and at the leaves incident with labeled edges are pairwise distinct.
\item For every unlabeled edge $e$ with leaf $u$, every unused label $b$, and every $v\in V(H)\setminus U$, we have $\epsilon(u,e)b\ne s(v)$.
\end{enumerate}
Then $f$ extends to an antimagic labeling of $G$.
\end{lemma}

\begin{proof}
We first give each vertex of $U$ a sum of large absolute value. We then distinguish these sums by interchanging labels on a few of the newly labeled edges.

Let $p$ be the number of unused labels, which is also the number of unlabeled edges. For each $v\in U$, let $t_v$ be the number of unlabeled edges incident with $v$. Thus $\sum_{v\in U}t_v=p$. Choose $\sigma_v\in\{-1,1\}$ such that $\epsilon(v,e)=\sigma_v$ for at least half of these edges. Pair each of these edges with sign $-\sigma_v$ at $v$ with a different edge of sign $\sigma_v$, and then pair the remaining edges arbitrarily, leaving one unpaired edge if $t_v$ is odd. An unpaired edge has sign $\sigma_v$ at $v$. We will give the two edges of each pair labels that differ by at least $p/2$, with the larger label on an edge of sign $\sigma_v$.

List the unused labels in increasing order. For $i\in[\lfloor p/2\rfloor]$, pair the $i$th label with the $(i+\lceil p/2\rceil)$th label; the two labels in a pair differ by at least $\lceil p/2\rceil$. Since $\sum_{v\in U}\lfloor t_v/2\rfloor\le\lfloor p/2\rfloor$, we can assign a different pair of labels to each pair of edges. Give the larger label to an edge of sign $\sigma_v$ at $v$. Assign the remaining unused labels arbitrarily to the unpaired edges.

Each pair of edges at $v$ contributes at least $p/2$ to $\sigma_vs(v)$, and an unpaired edge contributes a positive amount. At each $v\in U$, choose $\lfloor\ell_v/20\rfloor$ of the edges that received the larger labels of their pairs, and call them \defn{reserved} edges and their labels \defn{reserved labels}. There are enough such edges. Indeed, at most $\ell_v/12$ pendant edges at $v$ are labeled, so $t_v\ge11\ell_v/12$, and $v$ has $\lfloor t_v/2\rfloor\ge11\ell_v/24-1/2\ge\ell_v/20$ pairs, since $\ell_v\ge20$. Every reserved edge has sign $\sigma_v$ at its vertex $v\in U$, and its label is greater than $p/2$, since the $i$th smallest unused label is at least $i$. We will permute the labels on the reserved edges. Each of the at most $\ell_v/20$ reserved edges at $v$ then keeps a label greater than $p/2$, so any such permutation decreases $\sigma_vs(v)$ by at most $(\ell_v/20)(m-p/2)$. Before the permutation, each of the at most $\ell_v/12+d_H(v)$ labeled edges at $v$ contributes at least $-m$ to $\sigma_vs(v)$. Hence after any permutation of the labels on the reserved edges we have
\[
 \sigma_vs(v)\ge \left\lfloor\frac{t_v}2\right\rfloor\frac p2
 -\left(\frac{\ell_v}{12}+d_H(v)\right)m-\frac{\ell_v}{20}\Big(m-\frac p2\Big).
\]
Since $\ell_v\ge20(d_H(v)+1)$, we have $d_H(v)\le\ell_v/20-1$. We also have $\lfloor t_v/2\rfloor\ge11\ell_v/24-1/2$, $p/2\ge0.46m$ and $m-p/2\le0.54m$. Substituting these bounds gives
\begin{align*}
 \sigma_vs(v)&\ge\left[0.46\left(\frac{11\ell_v}{24}-\frac12\right)
 -\frac{\ell_v}{12}-\frac{\ell_v}{20}+1-0.54\frac{\ell_v}{20}\right]m
 =(0.0505\ell_v+0.77)m\\
 &>\frac{\ell_vm}{20}\ge m.
\end{align*}
Every leaf sum has absolute value at most $m$, so the sums at the vertices of $U$ differ from all leaf sums. The vertices of $V(H)\setminus U$ are incident with no unlabeled edge, so their sums are final. The labels of distinct leaves are distinct, so distinct leaves have sums of different absolute values. Together with (ii) and (iii), this shows that the sums at the vertices of $V(H)\setminus U$ and at all the leaves are pairwise distinct.

Since $\sigma_vs(v)>m$ for $v\in U$, it suffices to make the numbers $\sigma_vs(v)$, $v\in U$, pairwise distinct and different from all the numbers $|s(u)|$, $u\in V(H)\setminus U$. Each label on a reserved edge at $v$ occurs in $\sigma_vs(v)$ with coefficient one.

Suppose first that $U=\{v\}$. Then all the $p$ unlabeled edges are pendant edges at $v$, so $\ell_v\ge p\ge0.92m$. Let $u\in V(H)\setminus U$. Since $\ell_u<20(d_H(u)+1)$ and $d_H(u)\le e(H)$, we have $d_G(u)<21e(H)+20\le41\max\{e(H),1\}<0.041m$. Hence $|s(u)|\le d_G(u)m<0.046m^2\le\ell_vm/20<\sigma_vs(v)$, and we are done.

Suppose now that $|U|\ge2$. Then $|V(H)|\ge2$, so $e(H)\ge |V(H)|-1\ge1$. Since $H$ is connected, $d_H(v)\ge1$ for every $v\in U$, so $\ell_v\ge40$ and $v$ has at least two reserved edges. We consider the vertices of $U$ one at a time. When we consider a vertex $x$, we make $\sigma_xs(x)$ different from the numbers $\sigma_vs(v)$ at the previously considered vertices $v\in U$ and from the numbers $|s(u)|$, $u\in V(H)\setminus U$, while preserving all the inequalities obtained earlier. Since we only permute the labels on reserved edges, every $\sigma_vs(v)$ remains greater than $\ell_vm/20$. Suppose that $\sigma_xs(x)$ equals one of the numbers that it must avoid.

Suppose first that some $v\in U$ has at least $3|V(H)|$ reserved edges. Let $y=x$ if $x\ne v$, and let $y$ be any vertex of $U\setminus\{x\}$ if $x=v$. Fix a reserved label $b_0$ at $y$, and interchange it with a reserved label $b$ at $v$. Then $\sigma_ys(y)$ and $\sigma_vs(v)$ change by $b-b_0$ and $b_0-b$, respectively. There are at most $|V(H)|-2$ other numbers to compare with, namely the numbers $\sigma_us(u)$ at the other considered vertices $u\in U$ and the numbers $|s(u)|$, $u\in V(H)\setminus U$. Equality of a new number with one of these excludes at most one $b$ for each of the two new numbers, and equality of the two new numbers excludes at most one $b$. Since $v$ has more than $2(|V(H)|-2)+1$ reserved labels, a suitable $b$ exists.

Suppose now that every vertex of $U$ has fewer than $3|V(H)|$ reserved edges. In this case a single interchange at $x$ may not leave enough choices, and we use two interchanges that involve $x$ and two other vertices of $U$. Fix a reserved label $b_0$ at $x$, and let $k$ be the number of reserved edges at the vertices of $U\setminus\{x\}$. Since $\sum_{v\in U}\ell_v\ge\sum_{v\in U}t_v=p$, the number of reserved edges is $\sum_{v\in U}\lfloor\ell_v/20\rfloor\ge p/20-|V(H)|$. Moreover $p/20\ge0.046m>46e(H)\ge23|V(H)|$, since $m>1000e(H)$ and $|V(H)|\le e(H)+1\le2e(H)$. Since $x$ has fewer than $3|V(H)|$ reserved edges, it follows that $k>23|V(H)|-|V(H)|-3|V(H)|=19|V(H)|$. At each $v\in U\setminus\{x\}$, order the reserved labels cyclically, and write $b^+$ for the successor of a label $b$ in this order. Then $b^+\ne b$, since $v$ has at least two reserved edges.

\begin{figure}[!htbp]
\centering
\begin{tikzpicture}[of diagram]
\node[of open vertex,label=above:$x$] (x) at (0,0) {};
\node[of open vertex,label=above:$v$] (v) at (4.3,0) {};
\node[of open vertex,label=above:$w$] (w) at (8.6,0) {};
\node[of vertex] (lx) at (0,-1.35) {};
\node[of vertex] (lv1) at (3.45,-1.35) {};
\node[of vertex] (lv2) at (5.15,-1.35) {};
\node[of vertex] (lw) at (8.6,-1.35) {};
\draw[of red] (x)--(lx) node[midway,right=3pt] {$b_0\longmapsto b_1$};
\draw[of red] (v)--(lv1) node[midway,left=4pt] {$b_1\longmapsto b_0$};
\draw[of blue] (v)--(lv2) node[midway,right=4pt] {$b_1^+\longmapsto b_2$};
\draw[of blue] (w)--(lw) node[midway,right=3pt] {$b_2\longmapsto b_1^+$};
\end{tikzpicture}
\caption{The two interchanges in the proof of Lemma~\ref{lem:lots} when every vertex of $U$ has fewer than $3|V(H)|$ reserved edges. The open circles are the vertices $x,v,w$ of $U$, and the edges shown are reserved pendant edges. The solid red edges interchange $b_0$ and $b_1$, and the dashed blue edges interchange $b_1^+$ and $b_2$. All other edges and the directions are omitted.}
\label{fig:lots}
\end{figure}
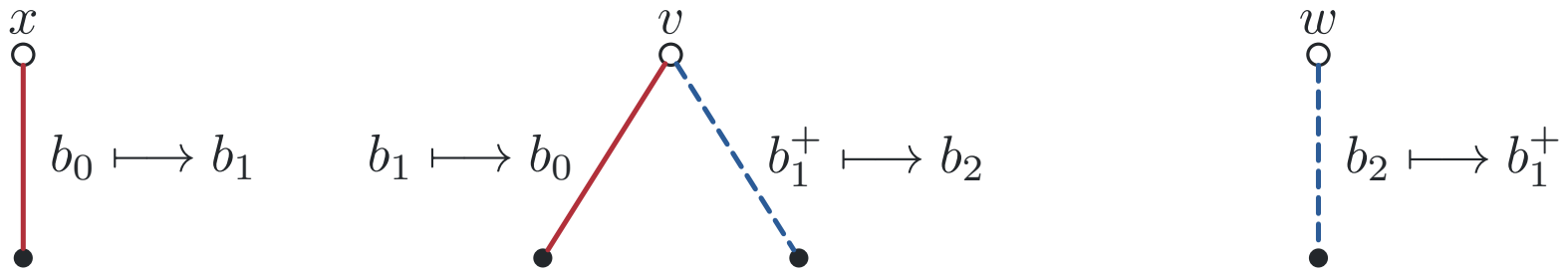

Choose an ordered pair $(b_1,b_2)$ of reserved labels at vertices $v$ and $w$ of $U\setminus\{x\}$, respectively, with $v\ne w$. Interchange $b_0$ with $b_1$ and $b_1^+$ with $b_2$, as in Figure~\ref{fig:lots}. This gives the new numbers
\[
 \sigma_xs(x)+b_1-b_0,\qquad \sigma_vs(v)+b_0+b_2-b_1-b_1^+,\qquad \sigma_ws(w)+b_1^+-b_2
\]
at $x$, $v$ and $w$, respectively. Let $S$ consist of the current numbers $\sigma_us(u)$, $u\in U$, and the numbers $|s(u)|$, $u\in V(H)\setminus U$. Thus $|S|\le |V(H)|$. We exclude a pair if one of the three new numbers lies in $S$ or two of them are equal; any other pair gives the required interchange. We count the excluded pairs among the $k^2$ ordered pairs of reserved labels at $U\setminus\{x\}$.
\begin{enumerate}
\item Fewer than $3|V(H)|k$ pairs have $v=w$, since each vertex has fewer than $3|V(H)|$ reserved edges.
\item At most $|V(H)|k$ pairs give a first number in $S$, since this number determines $b_1$.
\item At most $|V(H)|k$ pairs give a third number in $S$. Indeed, for fixed $b_2$, a value of the third number determines $b_1^+$ and hence $b_1$.
\item For fixed $b_1$, at most $|V(H)|+1$ labels $b_2$ make the second number equal to the first number or to a member of $S$.
\item For fixed $b_1$ and $w$, at most two labels $b_2$ at $w$ make the third number equal to the first or the second number, since these equations determine $b_2$ and $2b_2$, respectively. Since $|U|\le |V(H)|$, this excludes at most $2|V(H)|k$ pairs.
\end{enumerate}
In total at most $(8|V(H)|+1)k<k^2$ pairs are excluded, so a suitable pair exists. Repeating the argument for each vertex of $U$ completes the labeling.
\end{proof}

\begin{proof}[Proof of Theorem~\ref{thm:many}]
Since $G$ is connected, $m\ge n-1\ge10^{795}-1$. We first settle the case $e(H)=0$, and otherwise we construct a partial labeling to which Lemma~\ref{lem:lots} applies. If $e(H)=0$, then $G$ is a star. Its center $v$ is the only vertex of $H$, and $v\in U$ since $\ell_v=m\ge20$. The empty partial labeling satisfies the hypotheses of Lemma~\ref{lem:lots}, which therefore gives an antimagic labeling.

We may therefore assume that $e(H)\ge1$; recall that $m>1000e(H)$. Let $U$ be as in Lemma~\ref{lem:lots}. Every $v\in V(H)\setminus U$ satisfies $\ell_v<20(d_H(v)+1)$, so the vertices of $V(H)\setminus U$ are incident with fewer than $20(2e(H)+|V(H)|)\le60e(H)+20$ pendant edges in total. Since $G$ has $m-e(H)>999e(H)>60e(H)+20$ pendant edges, we have $U\ne\emptyset$. We now construct a partial labeling that satisfies the hypotheses of Lemma~\ref{lem:lots}.

\medskip\noindent\emph{Case 1: $e(H)\ge 10^{790}$.}
We obtain the partial labeling from an antimagic labeling, given by Theorem~\ref{thm:fewfew} or Theorem~\ref{thm:fewmany}, of a graph $G'$ with the same internal edges and at most $70e(H)$ edges, after multiplying its labels by a suitable integer $q$. Let $q=\lceil m/(70e(H))\rceil$. Then $\lfloor m/q\rfloor\le70e(H)$. Since $m>1000e(H)$, we have $1<m/(1000e(H))$, and hence $q<m/(70e(H))+1<1.07m/(70e(H))$. Thus $\lfloor m/q\rfloor>m/q-1>65.4e(H)-1\ge65e(H)$.

We choose a set of exactly $\lfloor m/q\rfloor$ edges to keep: all internal edges, all pendant edges at the vertices of $V(H)\setminus U$, and between one and $\lfloor\ell_v/12\rfloor$ pendant edges at each $v\in U$, where $\lfloor\ell_v/12\rfloor\ge1$ since $\ell_v\ge20$. Such a choice exists, since every number between the smallest and the largest possible numbers of kept edges is possible. The smallest number is at most $e(H)+(60e(H)+20)+|V(H)|<65e(H)$. The largest number is at least
\[
 \sum_{v\in U}\Big(\frac{\ell_v}{12}-1\Big)\ge\frac{m-e(H)-60e(H)-20}{12}-|V(H)|>70e(H),
\]
since $\sum_{v\in U}\ell_v\ge m-e(H)-(60e(H)+20)$ and $m>1000e(H)$.

Let $G'$ be the graph obtained from $G$ by deleting the leaves of the edges that are not kept. Each $v\in U$ is incident with an internal edge, since $H$ is connected and $|V(H)|\ge2$, and $v$ keeps a pendant edge. Hence the nonleaves of $G'$ are the vertices of $H$, and they induce $H$ in $G'$. Thus $G'$ is connected, has $e(H)\ge 10^{790}$ internal edges and $\lfloor m/q\rfloor\le70e(H)<1000e(H)$ edges, and hence has few leaves. Theorem~\ref{thm:fewfew} or Theorem~\ref{thm:fewmany}, according to the number of nonleaves, gives an antimagic labeling of $G'$. Multiply its labels by $q$ and use them on the kept edges of $G$. The labels used are $q,2q,\ldots,\lfloor m/q\rfloor q$, which are precisely the multiples of $q$ in $[m]$. All the current sums are multiples of $q$, whereas the unused labels and their negatives are not, since every multiple of $q$ in $[m]$ is used. Hence condition (iii) of Lemma~\ref{lem:lots} holds. Condition (ii) holds since the labeling of $G'$ is antimagic, and condition (i) holds since $\lfloor m/q\rfloor\le70e(H)<0.07m$. Thus Lemma~\ref{lem:lots} completes the labeling.

\medskip\noindent\emph{Case 2: $1\le e(H)<10^{790}$.}
Let $F$ consist of all the internal edges and all the pendant edges at the vertices of $V(H)\setminus U$. Each vertex of $H$ has positive degree in $H$, since $H$ is connected and $|V(H)|\ge2$, and $U\ne\emptyset$. Hence
\[
 \sum_{v\in V(H)\setminus U}(d_H(v)+1)\le(2e(H)-1)+(|V(H)|-1)\le3e(H)-1,
\]
and therefore $|F|\le e(H)+20(3e(H)-1)=61e(H)-20$. Every edge outside $F$ is a pendant edge at a vertex of $U$. For such an edge $e$ with leaf $u$, we call $\epsilon(u,e)$ the \defn{leaf sign} of $e$. If $e$ receives a label $b$, then $u$ has sum $\epsilon(u,e)b$. Choose $\tau\in\{-1,1\}$ such that at least half of the edges outside $F$ have leaf sign $\tau$. The following claim ensures that no sum on $V(H)\setminus U$ can occur at a leaf whose edge has leaf sign $\tau$. The unused labels $b$ with $-\tau b=s(v)$ for some $v\in V(H)\setminus U$ will then be placed on edges with leaf sign $\tau$.

\begin{localclaim}\label{cl:integer}
There is a partial labeling $f$ of $G$ that labels exactly the edges of $F$ and has the following properties. The sums at the vertices of $V(H)\setminus U$ and at the leaves incident with edges of $F$ are pairwise distinct. Moreover, for each $v\in V(H)\setminus U$, either $\tau s(v)\notin[m]$ or $\tau s(v)$ is the label of an internal edge.
\end{localclaim}

\begin{proof}
We label the edges of $F$ one at a time and forbid equalities between the sums at the vertices of $V(H)\setminus U$ and at the leaves incident with edges of $F$. In the undirected case large labels keep the sums at the nonleaves above $m$. In the directed case we use a spanning forest of $H$ with its roots in $U$ to keep $\tau s(v)$ outside $[m]$.

Let $g=10(|F|+1)$. In the directed case, the labels of the edges of a spanning forest will be chosen from sets of at least $g$ labels each, except for a few labels determined by others, and $g$ is more than the number of values that may be forbidden at each choice. Since $e(H)<10^{790}$ and $m\ge10^{795}-1$, we have $m>8\cdot10^4e(H)$; this is the only bound on $m$ used in this proof. Since $|F|\le61e(H)-20$, it gives $m>120g$. Call the vertices of $V(H)\setminus U$ and the leaves incident with edges of $F$ the \defn{target vertices}. There are at most $2|F|$ of them.

We label the edges of $F$ one at a time, and we use the following \defn{rule for equalities} to make the sums at the target vertices pairwise distinct. When we label an edge $e$, we forbid an equality between the sums at two target vertices if $e$ is the last edge chosen among the edges whose labels have nonzero coefficient in the difference of these two sums. Each such equality excludes at most one value of the label of $e$.

Suppose first that $G$ is undirected. Then $\tau=1$. Give the edges of $F$ distinct labels greater than $m/2$. Every target nonleaf $v$ has degree at least two, and all its incident edges belong to $F$, so $s(v)>m$. In particular $\tau s(v)\notin[m]$. Two distinct target vertices have different sets of incident edges, since otherwise every edge at either of them would join them, and they would form a component of $G$. Hence the difference of their sums has a nonzero coefficient. A label occurs in the sums at the two ends of its edge, and each of these sums is compared with fewer than $2|F|$ other sums. Thus fewer than $|F|+4|F|$ values are excluded when we label an edge, including the labels already used. Since $m/2-1>5|F|$, all the labels can be chosen.

Suppose now that $G$ is directed. We multiply all signs by $\tau$; thus an edge $e$ with label $a$ contributes $\tau\epsilon(v,e)a$ to $\tau s(v)$. For each $v\in V(H)\setminus U$, choose an edge $e_v$ of $H$ joining $v$ to a vertex whose distance from $U$ in $H$ is one less than that of $v$. The edges $e_v$ form a spanning forest of $H$ in which each component contains exactly one vertex of $U$, its \defn{root}. We call $e_v$ the \defn{parent edge} of $v$, its other end the \defn{parent} of $v$, and $v$ a \defn{child} of its parent. The vertices of $V(H)\setminus U$ are the \defn{nonroots}.

Our aim is to make $\tau s(v)\notin[m]$ at every nonroot $v$, except at some vertices where $\tau s(v)$ will be the label of an internal edge. We first label the edges of $F$ outside the forest. We then construct, from the bottom of the forest upward, a set of allowed labels for each parent edge. Finally we choose the labels of the parent edges from the roots downward.

\smallskip\noindent\emph{Edges outside the forest.}
For a nonroot $v$, let $s_0(v)$ be the sum of the contributions to $\tau s(v)$ of the edges of $F$ outside the forest. Thus $s_0(v)=0$ if $v$ is incident with no such edge. We label these edges first, in any order. If $v$ is incident with at least one of them, we require that $s_0(v)$ have distance at least $20g$ from every multiple of $m+1$. This requirement will give many allowed labels at the vertices with at most one child; see $(\ast)$ below. We impose this requirement when the last such edge at $v$ is labeled. Its possible labels give distinct values of $s_0(v)$ modulo $m+1$, so the requirement excludes at most $40g$ values. We also apply the rule for equalities to the contributions from outside the forest: for any two target vertices at which these contributions are different linear forms in the labels, we make the two contributions different. Each edge has two ends, so fewer than $80g+5|F|<m$ values are excluded when it is labeled.

\smallskip\noindent\emph{The ordinary rule.}
The labels of the parent edges are chosen from the roots downward, so the label of $e_v$ is chosen before the labels of the parent edges of the children of $v$. The ordinary rule allows a label for $e_v$ if every later choice among $g$ suitable allowed labels at each child keeps $\tau s(v)$ outside $[m]$. Let $v$ be a nonroot, and suppose that a set of allowed labels with at least $10g$ members has been constructed for the parent edge of each child of $v$. For each child $u$ of $v$, consider the contributions to $\tau s(v)$ of the allowed labels of $e_u$; these are distinct integers. Let $\mu^-$ be $s_0(v)$ plus the sum, over the children of $v$, of the $g$th smallest of these contributions, and let $\mu^+$ be $s_0(v)$ plus the sum of the $g$th largest contributions. If $v$ has no children, then $\mu^-=\mu^+=s_0(v)$. Let $\sigma=\tau\epsilon(v,e_v)$ and
\begin{equation}\label{eq:away}
 A_v=\{a\in[m]:\mu^-+\sigma a\le0\ \text{or}\ \mu^++\sigma a>m\}.
\end{equation}
Suppose that $e_v$ receives a label $a\in A_v$. If $\mu^-+\sigma a\le0$, then we may give the parent edge of each child of $v$ any of its $g$ allowed labels with the smallest contributions, independently, and then $\tau s(v)\le0$. If $\mu^++\sigma a>m$, then we may use the $g$ allowed labels with the largest contributions, and then $\tau s(v)>m$. In either case $\tau s(v)\notin[m]$. The complement of $A_v$ in $[m]$ consists of the integers $a$ with $-\mu^-<\sigma a\le m-\mu^+$. Thus it is an interval with at most $\max\{0,m-(\mu^+-\mu^-)\}$ members, and
\begin{equation}\label{eq:away-size}
 |A_v|\ge\min\{m,\mu^+-\mu^-\}.
\end{equation}
A set of allowed labels with $k$ members contributes at least $k-2g+1$ to $\mu^+-\mu^-$, since the $g$th largest and the $g$th smallest of $k$ distinct integers differ by at least $k-2g+1$.

The following observation turns the requirement on $s_0(v)$ into many allowed labels.
\begin{enumerate}[label=$(\ast)$,leftmargin=*]
\item Let $1\le t\le m$, and let $S$ be a set of integers that lie strictly between two consecutive multiples of $m+1$, each at distance at least $t$ from both. Then for each $\sigma\in\{-1,1\}$ there are at least $t$ labels $a\in[m]$ such that $s+\sigma a\notin[m]$ for every $s\in S$.
\end{enumerate}
To see this, let the two multiples be $j(m+1)$ and $(j+1)(m+1)$, and suppose first that $\sigma=1$. If $j\ge0$, then every $s\in S$ is at least $t$, so $s+a>m$ for the $t$ largest labels $a$. If $j\le-1$, then every $s\in S$ is at most $-t$, so $s+a\le0$ for the $t$ smallest labels $a$. If $\sigma=-1$, write $s-a=(s-(m+1))+(m+1-a)$. The numbers $s-(m+1)$ lie between $(j-1)(m+1)$ and $j(m+1)$, at distance at least $t$ from both, and $m+1-a$ runs through $[m]$ as $a$ does. Thus the case $\sigma=1$ applies.

\smallskip\noindent\emph{Path vertices and the end rule.}
The ordinary rule may give too few allowed labels at a vertex with only one child. Indeed, by \eqref{eq:away-size} the set for $e_v$ may then have about $2g$ fewer members than the set for the parent edge of the child, and along a long path these losses accumulate. Call a nonroot a \defn{path vertex} if it has exactly one child and is incident with no edge of $F$ outside the forest. A path vertex has degree two in $G$. On each maximal path of path vertices in the forest, group consecutive vertices into pairs, starting from the bottom; if their number is odd, the top vertex remains unpaired. Figure~\ref{fig:pair} shows a pair. For each pair we construct a set of allowed labels for the parent edge of its upper vertex as described in the proof of the subclaim below. For every other nonroot $v$ we use the ordinary rule, with one exception. Suppose that $v$ has exactly one child $u$, that $v$ is incident with an edge of $F$ outside the forest, and that the set $A_u$ for $e_u$ has fewer than $14g$ members. If $A_u$ contains $[g]$, let $A_u^*=[g]$; otherwise let $A_u^*=[m-g+1,m]$. The number $s_0(v)$ is far from the multiples of $m+1$, and the end rule uses this to obtain many allowed labels for $e_v$ even though $A_u$ is small. In the \defn{end rule} we let $A_v$ be the set of labels $a\in[m]$ such that $\tau s(v)\notin[m]$ whenever $e_v$ has label $a$ and $e_u$ has a label in $A_u^*$.

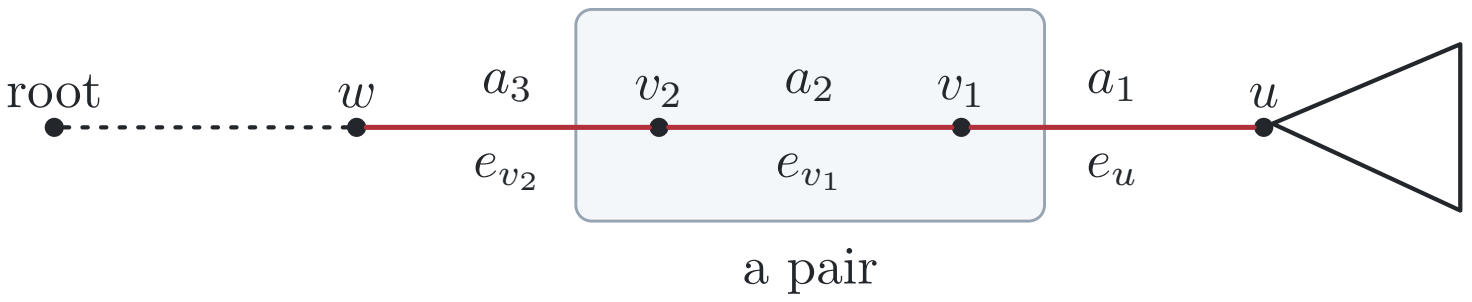
\begin{figure}[!htbp]
\centering
\begin{tikzpicture}[of diagram]
\draw[of region] (3.45,-.62) rectangle (6.55,.78);
\node[of vertex,label=above:root] (r) at (0,0) {};
\node[of vertex,label=above:$w$] (w) at (2,0) {};
\node[of vertex,label=above:$v_2$] (v2) at (4,0) {};
\node[of vertex,label=above:$v_1$] (v1) at (6,0) {};
\node[of vertex,label=above:$u$] (u) at (8,0) {};
\draw[of edge,dash pattern=on 1pt off 2.5pt] (r)--(w);
\draw[of red] (w)--(v2) node[midway,above=3pt] {$a_3$} node[midway,below=3pt] {$e_{v_2}$};
\draw[of red] (v2)--(v1) node[midway,above=3pt] {$a_2$} node[midway,below=3pt] {$e_{v_1}$};
\draw[of red] (v1)--(u) node[midway,above=3pt] {$a_1$} node[midway,below=3pt] {$e_u$};
\draw[of edge] (u)--(9.3,.55)--(9.3,-.55)--cycle;
\node[of panel] at (5,-.95) {a pair};
\end{tikzpicture}
\caption{Part of the forest in the proof of Claim~\ref{cl:integer}, with the root of the component to the left. The path vertices $v_1$ and $v_2$ form a pair, $u$ is the child of $v_1$, and the triangle stands for the part of the forest below $u$. The parent edges $e_u$, $e_{v_1}$ and $e_{v_2}$ receive the labels $a_1$, $a_2$ and $a_3$. If the pair is exceptional, as defined below, these three edges form its triple: $a_3$ and $a_1$ are chosen, and $a_2$ is determined by them so that $\tau s(v_1)=a_3$. The other edges at $u$ and $w$ and the directions are omitted.}
\label{fig:pair}
\end{figure}

\begin{subclaim}
Let $v$ be a nonroot that is not the lower vertex of a pair. Then the set of allowed labels constructed for $e_v$ has at least $10g$ members. It has at least $m/10$ members if $v$ is the upper vertex of a pair, and at least $12g$ members if $v$ is not a path vertex. If the end rule is used at $v$, then the set has at least $19g$ members, and $A_u^*\subseteq A_u$ for the child $u$ of $v$.
\end{subclaim}

\begin{proof}
We use induction from the bottom of the forest. If $v$ is not the upper vertex of a pair, then no child of $v$ is the lower vertex of a pair, since the parent of a lower vertex is the upper vertex of its pair. If $v$ is the lower vertex of a pair or an unpaired path vertex, then its child is not a path vertex or is the upper vertex of another pair. Hence by induction the set for the parent edge of this child has at least $12g$ members.

\emph{An unpaired path vertex $v$.} By \eqref{eq:away-size}, the ordinary rule gives at least $12g-2g+1>10g$ allowed labels.

\emph{A vertex $v$ that is not a path vertex.} If $v$ has at least two children, then by induction $\mu^+-\mu^-\ge2(10g-2g+1)>12g$, and \eqref{eq:away-size} gives $|A_v|>12g$. Otherwise $v$ is incident with an edge of $F$ outside the forest, since $d_G(v)\ge2$. Thus $s_0(v)$ has distance at least $20g$ from every multiple of $m+1$. If $v$ has no children, then $\tau s(v)=s_0(v)+\sigma a$ when $e_v$ has label $a$, and $(\ast)$ with $t=20g$ gives $|A_v|\ge20g$.

Suppose that $v$ has exactly one child $u$. If $|A_u|\ge14g$, then the ordinary rule gives $|A_v|\ge14g-2g+1>12g$. Suppose that $|A_u|<14g$. Then, by induction, $A_u$ was not constructed for a pair or by the end rule, since such sets have at least $m/10>14g$ and $19g$ members, respectively. Hence $A_u$ was constructed by the ordinary rule, and its complement in $[m]$ is an interval. Since $|A_u|\ge10g$, it follows that $A_u$ contains $[g]$ or $[m-g+1,m]$, so $A_u^*\subseteq A_u$. The contributions $\tau\epsilon(v,e_u)b$ of the labels $b\in A_u^*$ differ from a common multiple of $m+1$ by at most $g$. Hence the numbers $s_0(v)+\tau\epsilon(v,e_u)b$, $b\in A_u^*$, lie strictly between the same two consecutive multiples of $m+1$, at distance at least $19g$ from both. By $(\ast)$ with $t=19g$, the end rule gives $|A_v|\ge19g$.

\emph{A pair.} Let $v_1$ and $v_2$ be the lower and upper vertices of a pair, and let $u$ be the child of $v_1$; by induction, $A_u$ has at least $12g$ members. Denote the labels of $e_u$, $e_{v_1}$ and $e_{v_2}$ by $a_1$, $a_2$ and $a_3$, respectively. Since $v_1$ and $v_2$ have degree two, there are signs $\sigma_1,\sigma_2,\sigma_3\in\{-1,1\}$ such that
\[
 \tau s(v_1)=\sigma_1a_1+\sigma_2a_2,\qquad \tau s(v_2)=-\sigma_2a_2+\sigma_3a_3;
\]
the coefficient of $a_2$ changes sign because $e_{v_1}$ is an arc between $v_1$ and $v_2$. We first apply the ordinary rule at $v_1$. If it gives at least $m/5$ labels, then the ordinary rule at $v_2$ gives at least $m/5-2g+1\ge m/10$ labels by \eqref{eq:away-size}, since $m>120g$.

Suppose that the ordinary rule at $v_1$ gives fewer than $m/5$ labels. Since $s_0(v_1)=0$, the numbers $\mu^-$ and $\mu^+$ at $v_1$ are the $g$th smallest and the $g$th largest members of $\sigma_1A_u$. The $g$th largest member of $A_u$ is greater than $11g$, and its $g$th smallest member is at most $m-11g$. By \eqref{eq:away}, one of the following holds.
\begin{enumerate}
\item $\sigma_1=\sigma_2=1$. Then $A_{v_1}$ consists of the labels $a_2>m-\mu^+$. Since $|A_{v_1}|=\mu^+<m/5$, all these labels exceed $4m/5$.
\item $\sigma_1=1$ and $\sigma_2=-1$. Then $A_{v_1}$ consists of the labels $a_2\ge\mu^-$. Since $|A_{v_1}|<m/5$, we have $\mu^->4m/5$, and all these labels exceed $4m/5$.
\item $\sigma_1=-1$ and $\sigma_2=1$. Then $A_{v_1}$ consists of the labels $a_2\le-\mu^-$, where $-\mu^-$ is the $g$th largest member of $A_u$. Thus $-\mu^-<m/5$, and all these labels are less than $m/5$.
\end{enumerate}
If $\sigma_1=\sigma_2=-1$, then $\mu^--a_2<0$ for every $a_2$, so $A_{v_1}=[m]$; thus this case does not occur. In each of the three cases $|A_{v_1}|>11g$. We now apply the ordinary rule at $v_2$, where a label $a_2\in A_{v_1}$ contributes $-\sigma_2a_2$.
In case (1) all these contributions are less than $-4m/5$. Hence every $a_3\le4m/5$ satisfies $\mu^-+\sigma_3a_3\le0$ at $v_2$, and $|A_{v_2}|\ge m/10$. In case (2) all these contributions exceed $4m/5$. If $\sigma_3=1$, then every $a_3>m/5$ satisfies $\mu^++a_3>m$ at $v_2$, and again $|A_{v_2}|\ge m/10$. In case (3) all these contributions are negative. If $\sigma_3=-1$, then $\mu^--a_3<0$ for every $a_3$, and $A_{v_2}=[m]$.

In the two remaining situations, namely case (2) with $\sigma_3=-1$ and case (3) with $\sigma_3=1$, we call the pair \defn{exceptional} and construct the set for $e_{v_2}$ directly.
\begin{enumerate}[label=\textup{(E\arabic*)},leftmargin=*]
\item $\sigma_1=1$ and $\sigma_2=\sigma_3=-1$. Then $\tau s(v_1)=a_1-a_2$ and $\tau s(v_2)=a_2-a_3$, and all but at most $g-1$ members of $A_u$ exceed $4m/5$. Let the set for $e_{v_2}$ consist of the integers $a_3$ with $3m/5\le a_3\le3m/4$. For such $a_3$, choose $a_1\in A_u$ with $a_1>4m/5$, and let $a_2=a_1-a_3$. Then $1\le a_2\le m$, $\tau s(v_1)=a_3$, and $\tau s(v_2)=a_1-2a_3<0$.
\item $\sigma_1=-1$ and $\sigma_2=\sigma_3=1$. Then $\tau s(v_1)=-a_1+a_2$ and $\tau s(v_2)=-a_2+a_3$, and all but at most $g-1$ members of $A_u$ are less than $m/5$. Let the set for $e_{v_2}$ consist of the integers $a_3$ with $m/3\le a_3\le m/2$. For such $a_3$, choose $a_1\in A_u$ with $a_1<m/5$, and let $a_2=a_1+a_3$. Then $1\le a_2\le m$, $\tau s(v_1)=a_3$, and $\tau s(v_2)=-a_1<0$.
\end{enumerate}
In both cases $\tau s(v_1)=a_3$ is the label of the internal edge $e_{v_2}$, as the claim permits, and $\tau s(v_2)\notin[m]$. For each $a_3$ there are more than $11g$ choices of $a_1$, and $a_2$ is determined by $a_1$ and $a_3$. The set for $e_{v_2}$ has at least $3m/20-1$ members, which is more than $14g$ and at least $m/10$, since $m>120g$. This proves the subclaim.
\end{proof}

\smallskip\noindent\emph{Choosing the labels.}
We now label the parent edges from the roots downward. The parent edge of a child of a root receives a label from its allowed set. When the label $a$ of $e_v$ has been chosen, the rule used at $v$ \defn{permits} at least $g$ labels for the parent edge of each child of $v$. Under the ordinary rule, these are the $g$ allowed labels with the smallest contributions if $\mu^-+\sigma a\le0$, and the $g$ allowed labels with the largest contributions otherwise. Under the end rule, they are the labels in $A_u^*$. We choose the labels of these parent edges among their permitted labels. For an exceptional pair as above, we choose $a_3$ from the set for $e_{v_2}$ and then choose $a_1$ directly, as in (E1) or (E2); the label $a_2$ of the middle edge $e_{v_1}$ is then determined. We call $e_u$, $e_{v_1}$ and $e_{v_2}$ the \defn{triple} of the exceptional pair; see Figure~\ref{fig:pair}. The labels of all parent edges other than the middle edges of triples are independent variables, each with at least $g$ permitted values.

The triples of distinct exceptional pairs are disjoint. Indeed, two consecutive pairs on a maximal path of path vertices can share only the parent edge of the upper vertex of the lower pair, which is the child edge of the next pair. If the lower pair is exceptional, then the set for this edge lies in $[m/3,3m/4]$ and has more than $2g$ members. Its $g$th largest member exceeds $m/5$, and its $g$th smallest member is less than $4m/5$. Hence the ordinary rule at the lower vertex of the next pair gives at least $m/5$ labels, and the next pair is not exceptional.

We apply the rule for equalities to the independent variables. For this we check that, for any two target vertices $x$ and $y$, either the parts of $\tau s(x)$ and $\tau s(y)$ coming from the forest are different linear forms in the variables, or the contributions from outside the forest are different linear forms in the labels outside the forest. In the second case $s_0(x)\ne s_0(y)$ by the choice of these labels. Before the substitutions for the middle edges, the sums at $x$ and $y$ are different linear forms in the labels of $F$. Indeed, $x$ and $y$ have different sets of incident edges, as in the undirected case, and an edge joining them has opposite signs at its ends. A substitution for an exceptional pair changes only the contributions of its triple. At the four vertices $u$, $v_1$, $v_2$ and the parent $w$ of $v_2$, these contributions become
\[
 (-a_1,\,a_3,\,a_1-2a_3,\,a_3)\quad\text{in (E1)},\qquad
 (a_1,\,a_3,\,-a_1,\,-a_3)\quad\text{in (E2)}.
\]
These forms are nonzero, and the only two equal forms in either list are those at $v_1$ and $w$ in (E1).

Now let $x$ and $y$ be distinct target vertices, and suppose that their forms become equal after the substitutions. Each label occurring in the difference of their forms belongs to an edge at $x$ or $y$, and the substitution for a triple changes this difference by a multiple of the relation defining its middle label, which involves all three labels of the triple. Hence the difference before the substitutions is a combination of these relations, and the three edges of every triple involved are incident with $x$ or $y$. These three edges form the path $uv_1v_2w$, so $\{x,y\}$ is $\{v_1,v_2\}$, $\{v_1,w\}$ or $\{u,v_2\}$. Thus $\{x,y\}$ contains $v_1$ or $v_2$, which lie in no other triple, and the other vertex of $\{x,y\}$ is an interior vertex of no other triple, since consecutive pairs are not both exceptional. Therefore only one triple is involved. By the lists above, its contributions at $x$ and $y$ are equal only if $\{x,y\}=\{v_1,w\}$ in (E1). In that case $w$ is incident with an edge of $F$ outside the triple, since $d_G(w)\ge2$, whereas $v_1$ is not. This edge contributes a nonzero term in another variable or in the labels outside the forest, so the forms at $v_1$ and $w$ differ after all. This contradiction shows that the forms at any two target vertices remain different.

Each variable occurs in at most two labels and in the sums at at most four target vertices. When it is chosen, each of these labels must avoid at most $|F|$ other labels, and each of these sums must differ from fewer than $2|F|$ other sums at target vertices, by the rule for equalities. Hence at most $2|F|+4(2|F|)<g$ values are forbidden. Thus all the choices can be made, and the claim follows.
\end{proof}

We now complete the labeling in Case 2. Apply Claim~\ref{cl:integer}, and let $b$ be an unused label such that $-\tau b=s(v)$ for some $v\in V(H)\setminus U$. There are at most $|V(H)|$ such labels. We assign each of them to an edge with leaf sign $\tau$, using at most $\lfloor\ell_v/12\rfloor$ edges at each $v\in U$. This is possible: if $k_v$ edges outside $F$ at $v$ have leaf sign $\tau$, then $\sum_{v\in U}k_v\ge(m-|F|)/2$ by the choice of $\tau$, and hence
\[
 \sum_{v\in U}\min\{k_v,\lfloor\ell_v/12\rfloor\}
 \ge \sum_{v\in U}\Big(\frac{k_v}{12}-1\Big)\ge\frac{m-|F|}{24}-|V(H)|>|V(H)| .
\]
The new leaf sums are $\tau b$. If $\tau b=s(v)$ for some $v\in V(H)\setminus U$, then $\tau s(v)=b\in[m]$, and $b$ is the label of an internal edge by Claim~\ref{cl:integer}, a contradiction. Thus the new leaf sums differ from the sums on $V(H)\setminus U$, and they differ from the other leaf sums in absolute value. The remaining unused labels $b$ satisfy $-\tau b\ne s(v)$ by construction and $\tau b\ne s(v)$ by Claim~\ref{cl:integer}, for every $v\in V(H)\setminus U$. Hence conditions (ii) and (iii) of Lemma~\ref{lem:lots} hold. Condition (i) holds since $|F|+|V(H)|\le62e(H)<0.08m$. Thus Lemma~\ref{lem:lots} completes the proof.
\end{proof}

The argument in Case 2 uses $e(H)\ge1$ and $m>8\cdot10^4e(H)$, but not the bound $e(H)<10^{790}$ itself. Indeed $|F|+|V(H)|\le62e(H)<0.08m$ and $(m-|F|)/24-|V(H)|>|V(H)|$, and the only bound on $m$ used in the proof of Claim~\ref{cl:integer} is $m>8\cdot10^4e(H)$. In particular, for $n\ge10^{50}$ the conclusion of Theorem~\ref{thm:main} holds whenever $e(H)\le10^{45}$, since then $m\ge n-1>8\cdot10^4e(H)$; for $e(H)=0$ it follows directly from Lemma~\ref{lem:lots}.

\section[Proof of Theorem~\ref*{thm:fewfew}]{Proof of Theorem~\ref{thm:fewfew}}\label{sec:heavy}

In this section we prove Theorem~\ref{thm:fewfew}, the case of few leaves and few nonleaves.

\smallskip\noindent\emph{Outline of the proof.} We start from a random labeling that respects the intervals of Lemma~\ref{lem:indices}, and we break the equalities between sums one at a time, measuring the progress by $d(f)$ as in Lemma~\ref{lem:progress}. Since distinct leaves have sums of different absolute values, $d(f)\le|V(H)|\le10^{-15}e(H)$ for every labeling $f$, so few steps are needed. We keep the labels of the pendant edges fixed and interchange labels of internal edges only. To break an equality, we take an internal edge $e$ incident with exactly one of the two vertices with equal sums, interchange its label with the label of the central edge of a copy of a small tree, and interchange the labels of the other edges of this copy with those of a copy of the path $P_5$. We first choose many edge-disjoint copies of these trees and a labeling for which these copies give many choices (Claim~\ref{cl:initial}). We then show that, at each step, some pair of copies creates no new equality.

\begin{proof}[Proof of Theorem~\ref{thm:fewfew}]
We use the two trees in Figure~\ref{fig:trees}. Let $T$ be the tree with two adjacent vertices of degree three and four leaves. Denote the edge joining the two vertices of degree three by $e_0$ and the other edges by $e_1,\ldots,e_4$, with $e_1,e_3$ at one end of $e_0$ and $e_2,e_4$ at the other. Denote the edges of $P_5$ in order by $e'_1,\ldots,e'_4$.

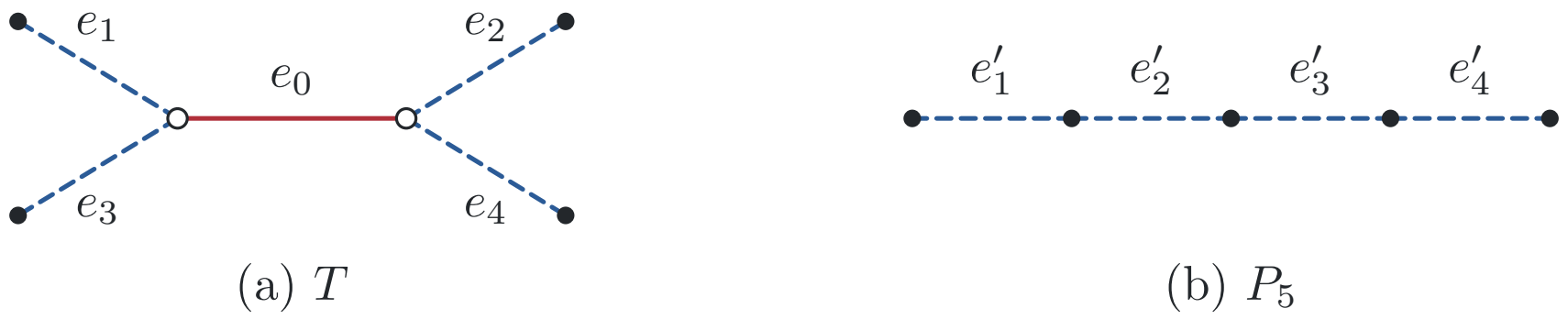
\begin{figure}[!htbp]
\centering
\begin{tikzpicture}[of diagram]
\draw[of red] (0,0)--(1.65,0) node[midway,above=3pt] {$e_0$};
\foreach \x/\dx/\y/\i in {0/-1.15/.7/1,0/-1.15/-.7/3,1.65/2.8/.7/2,1.65/2.8/-.7/4}{
 \draw[of blue] (\x,0)--(\dx,\y);
 \node[of vertex] at (\dx,\y) {};
 \node at ({.5*(\x+\dx)},{.94*\y}) {$e_{\i}$};}
\node[of open vertex] at (0,0) {};
\node[of open vertex] at (1.65,0) {};
\foreach \i in {1,...,4}{
 \draw[of blue] ({4.15+1.15*\i},0)--({5.3+1.15*\i},0)
 node[midway,above=3pt] {$e'_{\i}$};}
\foreach \i in {0,...,4}{\node[of vertex] at ({5.3+1.15*\i},0) {};}
\node[of panel] at (.825,-1.22) {(a) $T$};
\node[of panel] at (7.6,-1.22) {(b) $P_5$};
\end{tikzpicture}
\caption{The two trees used for an interchange. The solid red edge exchanges its label with an edge outside the two trees. The dashed blue edges $e_i$ and $e'_i$ exchange labels for each $i\in[4]$. The open circles mark the vertices of degree three in $T$. Other edges and directions are omitted.}
\label{fig:trees}
\end{figure}

Apply Lemma~\ref{lem:indices} with $F=\emptyset$. Let $U$ consist of the vertices of $H$ outside $V_0$ with degree at least $2\cdot10^{13}$ in $G$. The sum of $d_H(v)$ over the other vertices $v$ of $H$ is at most $2\cdot10^{13}|V(H)|+10^{-20}e(H)<0.021e(H)$. Every vertex in $U$ satisfies \eqref{eq:large-abs} for any labeling respecting the intervals. We take the copies of the two trees inside $H[U]$, so that their vertices have sums of large absolute value.

Choose families $\mathcal T$ and $\mathcal P$ of $\lfloor e(H)/20\rfloor$ copies of $T$ and $\lfloor e(H)/20\rfloor$ copies of $P_5$ in $H[U]$, respectively, all pairwise edge-disjoint. Indeed, $H[U]$ has at least $e(H)-0.021e(H)$ edges, and the copies chosen before use at most $9\lfloor e(H)/20\rfloor\le0.45e(H)$ edges, so more than $e(H)/2$ edges of $H[U]$ remain at each choice. Repeatedly deleting vertices of degree at most nine from the remaining graph removes at most $9|V(H)|$ edges. Each vertex of the resulting nonempty graph has at least five distinct neighbors, since at most two edges join any two vertices. Thus we can embed either tree greedily. Fix the edge orders indicated in Figure~\ref{fig:trees} on every copy.

Choose a uniform permutation of each interval on the edges of its index, independently for the different intervals. Let $f$ be this labeling, and let $\mathbf b(J)$ be the vector of labels on a copy $J$ in the order indicated in Figure~\ref{fig:trees}. In the following claim, (1) will ensure that the new sums at the ends of the moved edge are not leaf sums, and (2) will bound the number of copies for which an interchange creates a new equality.

\begin{localclaim}\label{cl:initial}
With positive probability both of the following hold.
\begin{enumerate}
\item For any list of at most two functions $Z(b)=c+\sigma b$ with $c\in\mathbb Z$, $|c|\le2m^2$, and $\sigma\in\{-1,1\}$, at least $3\cdot10^{-8}e(H)$ copies in $\mathcal T$ satisfy the following condition. If $b$ is the label of $e_0$ on the copy, then each $|Z(b)|$ that belongs to $[m]$ is the label of an internal edge.
\item After omitting at most $10^{-10}e(H)$ copies from each family, every nonzero linear form $\varphi$ with integer coefficients in $[-2,2]$ takes each value at most $2\cdot10^4$ times on the remaining vectors $\mathbf b(J)$ of that family.
\end{enumerate}
\end{localclaim}

\begin{proof}
For (1) fix the list and expose the label of $e_0$ on one copy. Expose the locations of the values $|Z(b)|$ that lie in $[m]$, once for each value. Each has conditional probability at least $0.99e(H)/m$ of being internal by Lemma~\ref{lem:indices}\textup{(a)}, since at most three edges of its index have been exposed. Thus the expected count is at least $\lfloor e(H)/20\rfloor(0.99e(H)/m)^2>4\cdot10^{-8}e(H)$. A transposition changes the count by at most ten. Indeed, it changes the labels of $e_0$ on at most two copies, and it changes whether a label is internal for at most two values, each having at most two preimages under each $|Z(b)|$. Apply \eqref{eq:tail} with $\nu=100m$ and $t=10^{-8}e(H)$ and sum over the fewer than $e(H)^8$ lists. The probability of failure is less than $1/10$.

For (2) fix a copy $J$ and a form. Expose the labels of $J$ and then those of $2\cdot10^4$ other given copies in its family, one copy at a time. In each of the other copies expose a label with nonzero coefficient last. At least $\min_j m_j-5(2\cdot10^4+1)>m/(1.1\cdot10^5)$ possible values remain for this label, and at most one of them gives the value on $J$. Since $\binom ab\le(3a/b)^b$ and $e(H)\le m$, the probability that at least $2\cdot10^4$ other copies in the family give the value on $J$ is at most
\[
 \binom{\lfloor e(H)/20\rfloor}{2\cdot10^4}\left(\frac{1.1\cdot10^5}m\right)^{2\cdot10^4}
 \le\left(\frac{3.3\cdot10^5}{4\cdot10^5}\right)^{2\cdot10^4}<10^{-120}.
\]
There are at most $5^5$ forms. Omit the copies $J$ for which some form takes its value on $J$ at least $2\cdot10^4$ more times. By Markov's inequality the probability of omitting more than $10^{-10}e(H)$ copies from either family is less than $1/10$.
\end{proof}

Fix a labeling given by Claim~\ref{cl:initial}. Since we interchange only labels of internal edges, the set $f(E(H))$ of internal labels stays fixed.

\smallskip\noindent\emph{Distinguishing the sums.}
Suppose two vertices $x$ and $y$ have equal sums. The graph $H$ has at least three vertices, since $e(H)\ge 10^{790}$ and at most two edges join any two vertices. By Lemma~\ref{lem:progress}\textup{(1)}, some internal edge $e$ is incident with exactly one of $x$ and $y$. Let $a$ be its current label. We replace $a$ by the label $b_0$ of the edge $e_0$ of a copy of $T$. Use Claim~\ref{cl:initial}\textup{(1)} for the two affine functions giving the new sums at the ends of $e$ in terms of $b_0$.

Discard the copies omitted in Claim~\ref{cl:initial}\textup{(2)}, those containing any previously changed edge, and those meeting $e$ or the vertex of $\{x,y\}$ not incident with $e$. Each step changes the labels of ten edges. Each step decreases $d(f)$, and $d(f)\le|V(H)|$, so there have been fewer than $|V(H)|$ earlier steps and fewer than $10|V(H)|$ edges have changed labels. Each vertex of $H$ belongs to at most $2|V(H)|$ copies in each family. Indeed, the copies are edge-disjoint, and each vertex of $H$ is incident with at most $2(|V(H)|-1)$ internal edges because at most two edges join any two vertices. To keep the new sums on the copies large in absolute value, discard also the copies meeting a vertex $v$ with $|s(v)|\le6m$ for the current sum $s(v)$. By \eqref{eq:large-abs} for the labeling fixed above, $|s(v)|$ has decreased by at least $10^{-5}d_G(v)m/2$ since the start at such a vertex $v\in U$. Since previous changes have altered the sums by at most $20|V(H)|m$ in total, these vertices have degree sum at most $4\cdot10^6|V(H)|$. Let $\mathcal T'$ consist of the remaining copies in $\mathcal T$ that satisfy the condition in Claim~\ref{cl:initial}\textup{(1)} for the two functions above, and let $\mathcal P'$ consist of the remaining copies in $\mathcal P$. The copies containing a changed edge number fewer than $10|V(H)|$ in each family, those meeting $e$ or the other vertex of $\{x,y\}$ at most $6|V(H)|$, and those meeting a vertex of small sum at most $4\cdot10^6|V(H)|$, since each vertex $v$ lies in at most $d_G(v)$ copies. Since $|V(H)|\le10^{-15}e(H)$, fewer than $10^{-10}e(H)+(16+4\cdot10^6)|V(H)|<5\cdot10^{-9}e(H)$ copies are discarded from each family, and hence $|\mathcal T'|,|\mathcal P'|>2\cdot10^{-8}e(H)$. When we use a copy in $\mathcal T'$ and a disjoint copy in $\mathcal P'$, each vertex of either copy is incident with at most three changed edges, so its new sum has absolute value greater than $m$.

For a copy of $T$ in $\mathcal T'$ with labels $b_0,\ldots,b_4$ and a copy of $P_5$ in $\mathcal P'$ with labels $b'_1,\ldots,b'_4$, we require the two copies to be disjoint. For brevity we call the copies of $P_5$ in $\mathcal P'$ \defn{paths}. We interchange $a$ and $b_0$, and we interchange $b_i$ and $b'_i$ for $1\le i\le4$. We count the pairs of copies that can create a new equality.

Fix the copy of $T$. At most $12|V(H)|$ paths meet it. The sets of indices $i$ of the labels $b'_i$ occurring in the six new sums on the copy of $T$ are distinct. They are the four singletons and $\{1,3\},\{2,4\}$. There are $15$ pairs of vertices of $T$, $12$ pairs of a vertex of $T$ and an end of $e$, and at most $6|V(H)|$ pairs of a vertex of $T$ and another nonleaf with unchanged sum. For each such pair the difference of the new sums is a nonzero linear form in $b'_1,\ldots,b'_4$ with coefficients in $[-2,2]$, plus a constant that does not depend on the path. Equality prescribes a value of this form, so by Claim~\ref{cl:initial}\textup{(2)} each pair excludes at most $2\cdot10^4$ paths, and these comparisons exclude at most $2\cdot10^4(27+6|V(H)|)$ paths. To compare a vertex of the copy of $T$ with a vertex of the copy of $P_5$, prescribe the latter vertex, its position on the path, and its at most two signs on path edges. This fixes its current sum and the coefficients of the $b'_i$. There are at most four sign choices at each position. There are six vertices of $T$, at most $|V(H)|$ choices for this vertex of $H$, and five positions on the path. Thus these comparisons exclude at most $6\cdot|V(H)|\cdot5\cdot4\cdot2\cdot10^4=2.4\cdot10^6|V(H)|$ paths unless the coefficients of all $b'_i$ cancel. This can happen only for a singleton, since consecutive pairs of indices on the path are different from $\{1,3\}$ and $\{2,4\}$. Cancellation then means that the two vertices receive exactly the same change, so no new equality arises.

Conversely, fix the path. Its five new sums have distinct nonempty supports in $b_1,\ldots,b_4$, and those at $e$ use only $b_0$. There are $21$ pairs among these seven sums and at most $7|V(H)|$ pairs of one of them and an unchanged nonleaf sum. As before, each pair whose difference depends on $b_0,\ldots,b_4$ excludes at most $2\cdot10^4$ copies of $T$ by Claim~\ref{cl:initial}\textup{(2)}, so these comparisons exclude at most $2\cdot10^4(21+7|V(H)|)$ copies of $T$. If the ends of $e$ receive the same change, their difference stays fixed. The sums at the leaves have absolute values in $[m]\setminus f(E(H))$. Claim~\ref{cl:initial}\textup{(1)} and the bounds on absolute values above therefore settle all comparisons with leaf sums.

We now count the excluded pairs. For each copy of $T$ we excluded at most $12|V(H)|+2\cdot10^4(27+6|V(H)|)+2.4\cdot10^6|V(H)|\le4\cdot10^6(|V(H)|+1)$ copies of $P_5$, and for each copy of $P_5$ at most $2\cdot10^4(21+7|V(H)|)\le4\cdot10^6(|V(H)|+1)$ copies of $T$. Since $|V(H)|+1\le2\cdot10^{-15}e(H)$ and $|\mathcal T'|,|\mathcal P'|>2\cdot10^{-8}e(H)$, at most
\[
 4\cdot10^6(|V(H)|+1)\big(|\mathcal T'|+|\mathcal P'|\big)\le8\cdot10^{-9}e(H)\big(|\mathcal T'|+|\mathcal P'|\big)<|\mathcal T'||\mathcal P'|
\]
pairs are excluded. Choose a remaining pair. The interchange creates no new equality and changes exactly one of $s(x)$ and $s(y)$, so it decreases $d(f)$ by Lemma~\ref{lem:progress}\textup{(2)}. Repeating this step gives an antimagic labeling, which proves Theorem~\ref{thm:fewfew}.
\end{proof}

\section[Proof of Theorem~\ref*{thm:fewmany}]{Proof of Theorem~\ref{thm:fewmany}}\label{sec:pieces}

In this section we prove Theorem~\ref{thm:fewmany}, the case of few leaves and many nonleaves.

\smallskip\noindent\emph{Outline of the proof.} For an undirected graph, giving the smallest labels to the pendant edges often distinguishes the sums at the leaves from those at the other vertices. For a digraph, the labels on incoming and outgoing arcs may cancel, even at a vertex of very large degree, so such a vertex may have a small sum, possibly equal to the sum at a leaf. We therefore do not rely on the sizes of the sums. Instead, we choose the labels of most internal edges simultaneously, using a matching in an auxiliary hypergraph, so that few sums are repeated, and we reserve a random set of integers that are used only as the new sums created by the final interchanges of labels. The idea of choosing many local labelings simultaneously and reserving values for the last part of the construction was suggested by Younso's work on graceful labelings of trees~\cite{Y}.

In Subsection~\ref{subsec:structure} we choose a set $W$ that contains all but a small proportion of the nonleaves, a set of internal edges covering $W$, called free edges, and among them exchange edges, no two of which meet in $W$. Lemma~\ref{lem:reserve} then labels most free edges through a matching given by Lemma~\ref{lem:round}, so that few sums are repeated. The sums at $W$ avoid a random reserved set of integers, and for every proposed interchange many exchange edges give new sums in this set that are pairwise distinct and avoid all current sums. In Subsection~\ref{sec:finish} we break each remaining equality by interchanging the label of a suitable internal edge with the label of an available exchange edge. In one case we add a second interchange to separate the sums at two vertices of large degree.

The labeling must be prepared for these interchanges, because interchanging the labels of two disjoint internal edges need not break an equality, even when only one sum is repeated. For odd $q\ge7$, label the edges of a path with $q$ edges, in order, by $1,3,4,\ldots,q-1,q,2$. The two leaves have sums $1$ and $2$. The other sums are $4$, the odd numbers $2j+1$ for $3\le j\le q-1$, and $q+2$. Thus the only repeated sum is $q+2$, attained between the labels $q$ and $2$ and between $(q+1)/2$ and $(q+3)/2$. Consider two disjoint internal edges with labels $b$ and $c$. Unless $\{b,c\}=\{3,q\}$, there is a sign $\sigma\in\{-1,1\}$ such that the edges labeled $b+\sigma$ and $c+\sigma$ are adjacent to the edges labeled $b$ and $c$, respectively. After the interchange, the vertex between $c$ and $b+\sigma$ and the vertex between $b$ and $c+\sigma$ both have sum $b+c+\sigma$. Interchanging $3$ and $q$ keeps the middle occurrence of $q+2$ and creates another one, between $q-1$ and $3$. Thus no interchange of two disjoint internal edges makes all the sums distinct. On the other hand, interchanging the adjacent labels $q-1$ and $q$ works: the two new sums are $2q-2$ and $q+1$, which are even, different from $4$ and different from each other.

Throughout this section we assume the hypotheses of Theorem~\ref{thm:fewmany}. Since $|V(H)|\le e(H)+1$, they give
\begin{equation}\label{eq:ratio}
 e(H)\ge 10^{790},\qquad m\le 1000e(H),\qquad 10^{-15}e(H)<|V(H)|\le e(H)+1.
\end{equation}

\subsection{Structure and labeling}\label{subsec:structure}

This subsection chooses the free edges and the exchange edges and proves Lemma~\ref{lem:reserve}, which gives the labeling used in Subsection~\ref{sec:finish}.

\subsubsection{A matching or a small vertex cover}\label{subsec:cover}

We divide $V(H)$ into sets $W$ and $X$. In the proof of Lemma~\ref{lem:reserve} we use a matching in a hypergraph to distinguish the sums at most of the vertices in $W$. We keep $X$ small to bound the number of equalities still to be resolved. We also choose a family of internal edges, called \defn{candidates}, from which we will select the edges for interchanges. No two candidates will meet in $W$.

Let $X_0=\{v\in V(H):d_G(v)>10^{95}\}$. Since the degrees in $G$ sum to $2m\le2000e(H)$, we have $|X_0|\le2m/10^{95}\le 2\cdot10^{-92}e(H)$. The set $W$ will be disjoint from $X_0$, so the vertices whose sums we determine through the hypergraph matching have degree at most $10^{95}$ in $G$. Let $M$ be a maximum matching of $H-X_0$. If $M$ is large, its edges will serve as candidates. Otherwise $X_0$ and the vertices of $M$ form a small set $X$ that meets every internal edge, and the candidates will join $W$ to $X$.

\medskip\noindent\emph{Case (I): $|M|\ge10^{-69}e(H)$.}
Let $X=X_0$ and $W=V(H)\setminus X$. Choose $\lceil10^{-69}e(H)\rceil$ edges of $M$ as candidates. We keep the whole matching $M$ in the construction below.

\medskip\noindent\emph{Cases (II) and (III): $|M|<10^{-69}e(H)$.} These two cases are distinguished in Subsection~\ref{subsec:exchange}. Add the vertices incident with edges of $M$ to $X_0$ to form $X$, and let $W=V(H)\setminus X$. Then
\begin{equation}\label{eq:cover}
 |X|\le3\cdot10^{-69}e(H),\qquad E(H[W])=\emptyset .
\end{equation}
Indeed, two adjacent vertices of $W$ would give an edge enlarging $M$. Every vertex of $W$ has a neighbor in $X$, since $H$ is connected. At each vertex of $W$ of degree at most $10^{20}$ in $G$, choose one incident internal edge as a candidate. These candidates are distinct, since each has only one end in $W$. At most $2000e(H)/10^{20}=2\cdot10^{-17}e(H)$ vertices have degree greater than $10^{20}$, and $|W|\ge |V(H)|-|X|>10^{-15}e(H)-3\cdot10^{-69}e(H)$. Hence there are at least $9\cdot10^{-16}e(H)$ candidates.

\subsubsection{The free edges}\label{subsec:free}

We choose a set $F$ of internal edges covering $W$ and containing all candidates, and call its members \defn{free edges}. In the proof of Lemma~\ref{lem:reserve} the labels of most free edges are chosen through the hypergraph matching, and these labels control the sums at the vertices of $W$. In Case (I) take all edges of $M$ and choose one incident internal edge at each vertex of $W$ missed by $M$. Such an edge exists since $H$ is connected. The vertices missed by $M$ in $W$ form an independent set. Moreover, for each $uv\in M$, the added edges meet at most one of $u$ and $v$. Otherwise the edges $xu$ and $vy$ added at distinct vertices $x$ and $y$ missed by $M$ could replace $uv$ in $M$, contrary to the choice of $M$ as a maximum matching.

In Cases (II) and (III) choose one incident internal edge at each vertex of $W$, keeping its candidate if it has one. This is possible by \eqref{eq:cover}. In all cases $F$ is fixed before we assign indices. No two edges of $F$ are parallel. Indeed, an edge of $F$ chosen at a vertex $x\in W$ missed by $M$ is the only edge of $F$ at $x$, and the edges of $M$ are disjoint. Since each edge of $F$ covers at most two vertices of $W$, we have $|F|\ge|W|/2>4\cdot10^{-16}e(H)$.

Apply Lemma~\ref{lem:indices} with this set $F$, and fix the resulting indices and intervals. By Lemma~\ref{lem:indices}\textup{(a)} and $|F|>4\cdot10^{-16}e(H)$, we have $k_j\ge0.999|F|/10^5-e(H)^{2/3}\ge10^{-16}e(H)/10^5=10^{-21}e(H)$ for each $j\in[10^5]$.

\subsubsection{The exchange edges and the pieces}\label{subsec:exchange}

We now choose the \defn{exchange edges} from the candidates. In Case (I) take all the candidates. In Cases (II) and (III) every candidate has one end in $X$, and an interchange also changes the sum at this end. We want this end to have a sum of large absolute value, so that it cannot become equal to the sum at a vertex of small degree, and we want all exchange edges to have the same sign at these ends. Let $U=\{u\in X\setminus V_0:d_G(u)\ge10^{53}\}$, with $V_0$ as in Lemma~\ref{lem:indices}\textup{(c)}. A candidate misses $U$ only if its end in $X$ has degree less than $10^{53}$ or lies in $V_0$. Hence at most $10^{53}|X|+\sum_{v\in V_0}d_G(v)\le10^{53}|X|+10^{-20}e(H)$ candidates miss $U$. Among the other candidates, keep those whose sign at their end in $U$ is the more frequent one, and call them the \defn{retained} candidates. By \eqref{eq:cover} at least
\[
 (9\cdot10^{-16}-3\cdot10^{-16}-10^{-20})e(H)/2> 10^{-16}e(H)
\]
candidates remain. Each end in $U$ satisfies \eqref{eq:large-abs}.

\medskip\noindent\emph{Case (II): some $z\in U$ is incident with at least $10^{-39}e(H)$ retained candidates.} Take $\lceil10^{-39}e(H)\rceil$ of these candidates at this one vertex as exchange edges.

\medskip\noindent\emph{Case (III): every $u\in U$ is incident with fewer than $10^{-39}e(H)$ retained candidates.} Take any $\lceil10^{-17}e(H)\rceil$ of the retained candidates as exchange edges.

No two exchange edges meet in $W$. In Cases (II) and (III) all exchange edges have the same sign at their ends in $U$ and their ends in $W$ have degree at most $10^{20}$ in $G$.

\begin{figure}[!htbp]
\centering
\begin{tikzpicture}[of diagram]
\foreach \ox in {0,5.3,10.6}{
 \draw[of region] (\ox,2.0) rectangle (\ox+4.5,2.85);
 \draw[of region] (\ox,0) rectangle (\ox+4.5,1.45);
 \node[of panel] at (\ox+.3,2.43) {$X$};
 \node[of panel] at (\ox+.3,.72) {$W$};}
% (a) Case (I)
\node[of vertex,label=left:$u$] (u) at (1.55,.85) {};
\node[of vertex,label=left:$v$] (v) at (1.05,.3) {};
\node[of vertex] (x1) at (2.15,.3) {};
\node[of vertex] (x2) at (2.35,1.15) {};
\node[of vertex] (p) at (3.05,.3) {};
\node[of vertex] (q) at (3.95,.3) {};
\node[of vertex] (y) at (3.7,1.15) {};
\node[of vertex] (z) at (3.4,2.43) {};
\node[of vertex] at (1.6,2.43) {};
\draw[of red] (u)--(v);
\draw[of blue] (u)--(x1);
\draw[of blue] (u)--(x2);
\draw[of red] (p)--(q);
\draw[of blue] (y)--(z);
\node[of panel] at (2.25,-.4) {(a) Case (I)};
% (b) Case (II)
\node[of open vertex,label=above:$z$] (hub) at (7.45,2.43) {};
\node[of vertex] (xb1) at (6.15,2.43) {};
\node[of vertex] (xb2) at (9.25,2.43) {};
\foreach \x/\i in {6.15/1,6.8/2,7.45/3,8.1/4,8.75/5}{\node[of vertex] (t\i) at (\x,.5) {};}
\draw[of blue] (t1)--(xb1);
\draw[of red] (t2)--(hub);
\draw[of red] (t3)--(hub);
\draw[of red] (t4)--(hub);
\draw[of blue] (t5)--(xb2);
\node[of panel] at (7.55,-.4) {(b) Case (II)};
% (c) Case (III)
\node[of vertex] (xc) at (11.4,2.43) {};
\node[of open vertex] (u1) at (12.3,2.43) {};
\node[of open vertex] (u2) at (13.2,2.43) {};
\node[of open vertex] (u3) at (14.1,2.43) {};
\foreach \x/\i in {11.4/1,11.95/2,12.6/3,13.2/4,13.8/5,14.4/6}{\node[of vertex] (c\i) at (\x,.5) {};}
\draw[of blue] (c1)--(xc);
\draw[of red] (c2)--(u1);
\draw[of red] (c3)--(u1);
\draw[of red] (c4)--(u2);
\draw[of red] (c5)--(u3);
\draw[of blue] (c6)--(u3);
\node[of panel] at (12.85,-.4) {(c) Case (III)};
\end{tikzpicture}
\caption{The free edges and the exchange edges chosen in Subsections~\ref{subsec:cover}--\ref{subsec:exchange}. Solid red edges are exchange edges, dashed blue edges are the other free edges, and open circles are vertices of $U$. All other edges and the directions are omitted. (a) In Case (I) the free edges at $u$, including the edge $uv$ of $M$, form a piece that is a star centered in $W$. (b) In Case (II) all exchange edges meet one vertex $z\in U$. (c) In Case (III) every vertex of $U$ meets fewer than $10^{-39}e(H)$ exchange edges. In Cases (II) and (III) the set $W$ is independent in $H$ and every piece is a single edge.}
\label{fig:pieces}
\end{figure}
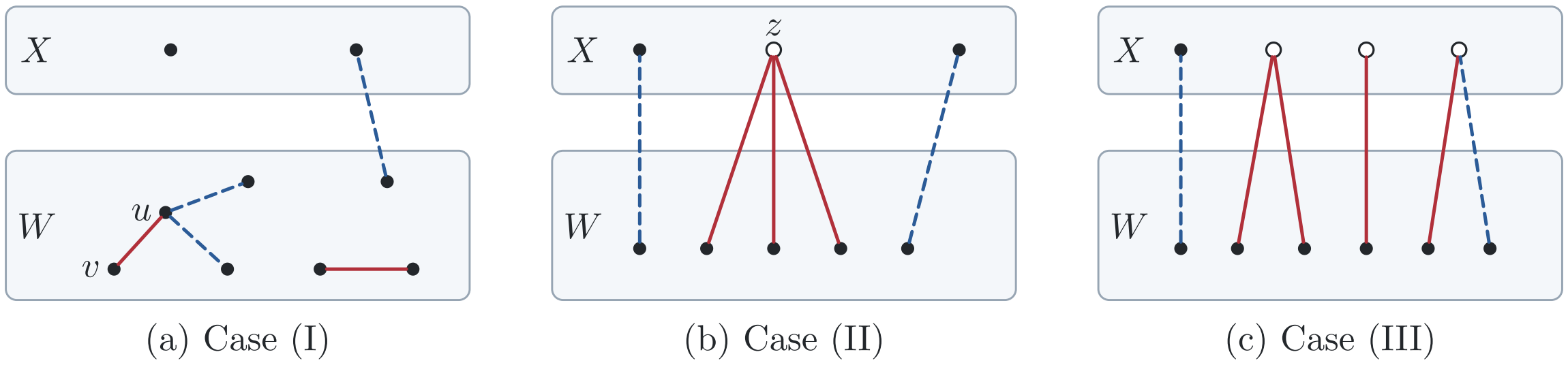

Free edges with a common end in $W$ contribute to the same sum, so in the proof of Lemma~\ref{lem:reserve} we label them together. To group them, consider the graph whose vertices are the edges of $F$, two of them being adjacent if they have a common end in $W$. The edge sets of $F$ forming the components of this graph are the \defn{pieces}. In Case (I) each piece with at least two edges is a star centered in $W$ by the construction of $F$. In Cases (II) and (III) all pieces are single edges. Each piece contains at most one exchange edge. Figure~\ref{fig:pieces} illustrates the three cases.

For each piece $J$ let $W(J)$ be the set of vertices of $W$ incident with its edges. These sets partition $W$. For $v\in W$ let $F_v$ consist of the free edges incident with $v$. To estimate the probabilities for the labels of a piece one edge at a time, we use the following association. With each $e\in J$ we associate a vertex $v\in W(J)$ with $F_v=\{e\}$, different vertices for different edges. If $J$ is a star with at least two edges, we use its leaves, which lie in $W$ and satisfy $F_v=\{e\}$ by the construction of $F$. If $J$ consists of one edge, we use one of its ends in $W$. Thus at most one vertex of $W(J)$ is not associated with an edge, namely the center of a star or the other end of a single edge. Hence $|J|\le |W(J)|\le |J|+1$. Moreover $|J|\le10^{95}$, since the center of a star lies in $W$ and has degree at most $10^{95}$.

\subsubsection{Available exchange edges}\label{sec:reserve}

Keeping the sets and edges chosen above, we now seek a labeling $f$ with few repeated sums. To decrease $d(f)$ we will interchange the label $a$ of an internal edge with the label $b$ of an exchange edge. We arrange for the new sums at the ends of the edges involved to avoid $S_f$ and the few sums introduced by earlier interchanges.

Let $f$ be a labeling that respects the intervals. For an exchange edge $e$ with label $b$ and an end $v\in W$, call $\defq{\tilde{s}_v}=s_f(v)-\epsilon(v,e)b$ the \defn{residual sum} at $v$. No two exchange edges meet in $W$. Giving $e$ the label $a$ changes the sum at $v$ to $\tilde{s}_v+\epsilon(v,e)a$. The new sums at the ends of an edge receiving $b$ are affine functions of $b$.

Let $a\in[m]$ and let $\mathcal Z$ be a set of at most two distinct functions $Z(b)=c+\sigma b$ with $c\in[-2m^2,2m^2]$ and $\sigma\in\{-1,1\}$. In an interchange, $a$ will be the label of an internal edge that receives the label $b$ of an exchange edge $e$, and the functions in $\mathcal Z$ will give the new sums at the ends of that internal edge. For the proposed interchange consider the numbers
\begin{equation}\label{eq:requests}
 \tilde{s}_v+\epsilon(v,e)a\quad(v\in W\text{ incident with }e),\qquad
 Z(b)\quad(Z\in\mathcal Z).
\end{equation}
Given a set $Y$ of integers, call $e$ \defn{available} for $(a,\mathcal Z,Y)$ if the numbers in \eqref{eq:requests} are pairwise distinct and avoid $S_f\cup Y$. Write $p$ for the number of exchange edges, and $t$ for the number of expressions in \eqref{eq:requests}. Their values in the three cases are as follows.
\begin{equation}\label{eq:betas}
\begin{array}{c|ccc}
 &\text{Case (I)}&\text{Case (II)}&\text{Case (III)}\\ \hline
 p&\lceil10^{-69}e(H)\rceil&\lceil10^{-39}e(H)\rceil&\lceil10^{-17}e(H)\rceil\\
  t&2+|\mathcal Z|&1+|\mathcal Z|&1+|\mathcal Z|
\end{array}
\end{equation}
In the following lemma, (1) bounds the number of equalities that remain to be broken, and (2) gives many available exchange edges for each interchange in Subsection~\ref{sec:finish}. In Case (II) every interchange also changes the sum at $z$; property (3) will give an internal edge that separates $z$ from a vertex $y$ with $s(z)=s(y)$.

\Needspace{6\baselineskip}
\begin{lemma}\label{lem:reserve}
Under \eqref{eq:ratio}, there is a labeling $f$ of $G$ that respects the intervals fixed in Subsection~\ref{subsec:free}, with the following properties.
\begin{enumerate}
\item $d(f)\le |X|+4\cdot10^{-93}e(H)$.
\item For all $a,\mathcal Z$ as above and all $Y$ with $|Y|\le8d(f)+3$, the number of exchange edges available for $(a,\mathcal Z,Y)$ is at least $3\cdot10^{-89}e(H)$ in Case~\textup{(I)}, $3\cdot10^{-54}e(H)$ in Case~\textup{(II)} and $3\cdot10^{-32}e(H)$ in Case~\textup{(III)}. In Case~\textup{(III)} it is at least $1.8\cdot10^{-27}e(H)$ if $|\mathcal Z|\le1$.
\item In Case~\textup{(II)} let $\sigma$ be the common sign at $z$ on the exchange edges. If $y\in X\setminus\{z\}$ satisfies $\epsilon(z,e)-\epsilon(y,e)=\sigma$ for every internal edge $e$, then $s(z)\ne s(y)$ in every labeling obtained by permuting the internal labels of $f$.
\end{enumerate}
\end{lemma}

\Needspace{12\baselineskip}
\subsubsection[Proof of Lemma~\ref*{lem:reserve}]{Proof of Lemma~\ref{lem:reserve}}\label{subsec:proof-reserve}

\noindent\emph{Proof.}
Call the edges outside $F$ the \defn{fixed edges}. They include all pendant edges. First we label the fixed edges and use Lemma~\ref{lem:round} to label most pieces, and then we assign the remaining labels arbitrarily within their intervals. The few vertices whose sums are then not controlled are counted in (1), and their sums are among the values avoided in (2). The proof has six steps.
\begin{enumerate}[leftmargin=*,itemsep=4pt]
\item \emph{Construct the hypergraph.} Label the fixed edges at random, reserve a random set of integers for the sums created later, and represent each choice for a piece by a weighted hyperedge.
\item \emph{Estimate a single choice.} Bound the probability of an affine equation in the random labels of Step~1 and the probability of avoiding the leaf sums.
\item \emph{Estimate the expected weighted degrees.} Show that each piece has expected weighted degree close to one, that each label and each sum has expected weighted degree at most about one, and that the available exchange edges have a large expected weighted count.
\item \emph{Prescribe several vertices of the hypergraph.} Bound the weighted codegrees and verify the intersection bound required in Lemma~\ref{lem:round}.
\item \emph{Obtain the estimates simultaneously.} Use concentration to make all these estimates hold at once.
\item \emph{Choose the matching and complete the labeling.} Apply Lemma~\ref{lem:round}, bound the number of equal residual sums in different matched pieces, assign the remaining labels, and verify \textup{(1)}--\textup{(3)}.
\end{enumerate}

\Needspace{5\baselineskip}
\begin{center}
\bfseries Step 1: constructing the hypergraph
\end{center}

For each $j\in[10^5]$, choose a uniform permutation of $I_j$ on the edges of index $j$, independently for the different $j$. We call these the \defn{preliminary permutations}, and the labels they give the \defn{preliminary labels}. Keep the labels of the fixed edges, which we call \defn{fixed labels}, and let $T_j$ be the set of the $k_j$ labels on the free edges of index $j$. The members of the sets $T_j$ are the \defn{free labels}; they will be redistributed among the free edges. Next we choose a random set $\mathcal R$ of integers that we reserve for the interchanges in Subsection~\ref{sec:finish}: the sums at the vertices of $W$ in pieces labeled through the matching will avoid $\mathcal R$, whereas the new sums created by the interchanges will lie in $\mathcal R$. Independently include each integer of $[-4m^2,4m^2]$ in $\mathcal R$ with probability $0.018$; we call these random choices the \defn{membership trials} for $\mathcal R$.
Let $\mathcal L$ be the set of the sums at the leaves under the preliminary labels. For $v\in W$ let $s_0(v)$ be the sum on the fixed edges incident with $v$.

For each integer $s$ let $\eta_s=\mathbb P(s\notin\mathcal L)$. If $|s|\notin[m]$, then $\eta_s=1$. If $|s|\in I_j$, then $\eta_s$ is one minus the proportion of edges of index $j$ that are pendant edges with sign $\operatorname{sgn}(s)$ at their leaves. Internal edges are not pendant edges, so Lemma~\ref{lem:indices}\textup{(a)} and $m\le1000e(H)$ give
\begin{equation}\label{eq:pi}
 \eta_s\ge0.998e(H)/m\ge1/2000.
\end{equation}
This also holds when $|s|\notin[m]$.

For a piece $J$, a \defn{choice} for $J$ assigns to the edges of $J$ of each index $j$ distinct labels in $T_j$. Its \defn{initial weight} is the probability that this assignment arises when, for each $j$, the edges of $J$ of index $j$ receive a uniform injection into $T_j$, independently for different $j$. For a choice with labels $b_e$, $e\in J$, the sum at $v\in W(J)$ is
\begin{equation}\label{eq:affine}
 s_v=s_0(v)+\sum_{e\in F_v}\epsilon(v,e)b_e .
\end{equation}
Let $E_J$ consist of the edges of $J$ and all fixed edges incident with $W(J)$. Thus $|E_J|\le10^{194}$. We discard a choice if some $s_v=0$, two sums have the same absolute value, or some $|s_v|$ is the label on an edge of $E_J$. These restrictions allow us to estimate the probability of avoiding the leaf sums after exposing the labels on $E_J$.

\begin{figure}[!htbp]
\centering
\begin{tikzpicture}[of diagram]
\node[of vertex,label=right:$u$] (c) at (1.3,1.05) {};
\node[of vertex,label=below:$v_1$] (v1) at (.3,0) {};
\node[of vertex,label=below:$v_2$] (v2) at (2.3,0) {};
\draw[of red] (c)--(v1) node[midway,above left=1pt] {$b_1$};
\draw[of blue] (c)--(v2) node[midway,above right=1pt] {$b_2$};
\draw[of edge,line width=.5pt] (c)--(.75,1.7);
\draw[of edge,line width=.5pt] (v1)--(-.45,.35);
\draw[of edge,line width=.5pt] (v2)--(3.05,.35);
\node[of panel] at (1.3,-1.0) {(a) a choice for $J$};
\draw[of region] (4.55,.05) rectangle (12.05,1.05);
\node[of panel] at (4.75,1.3) {$e$};
\node[of set] at (5.25,.55) {$J$};
\node[of set] at (6.75,.55) {$b_1$};
\node[of set] at (7.85,.55) {$b_2$};
\node[of set] at (9.35,.55) {$s_u$};
\node[of set] at (10.45,.55) {$s_{v_1}$};
\node[of set] at (11.55,.55) {$s_{v_2}$};
\node[of panel] at (5.25,-.3) {piece};
\node[of panel] at (7.3,-.3) {free labels};
\node[of panel] at (10.45,-.3) {sums};
\node[of panel] at (8.3,-1.0) {(b) the hyperedge $e$ of this choice};
\end{tikzpicture}
\caption{(a) A piece $J$ that is a star with center $u$ and leaves $v_1,v_2$ in $W$. A choice gives the free edges $uv_1$ and $uv_2$ the labels $b_1$ and $b_2$; the solid red edge is an exchange edge, and the thin edges are fixed edges. The leaves $v_1$ and $v_2$ are the vertices associated with the two free edges. (b) The hyperedge $e$ of this choice consists of the piece $J$, the free labels $b_1,b_2$ and the sums $s_u,s_{v_1},s_{v_2}$ given by \eqref{eq:affine}. These lie in the three vertex sets of $\mathcal H$ representing the pieces, the free labels and the sums.}
\label{fig:hyperedge}
\end{figure}
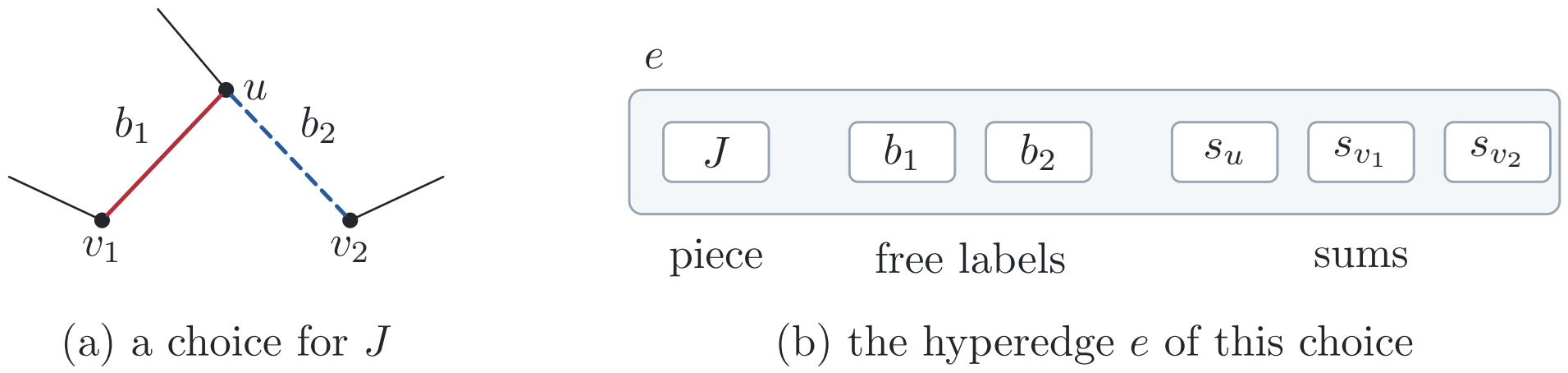

Form a hypergraph $\mathcal H$ with three disjoint vertex sets representing the pieces, the free labels, and the possible sums. Even if a label and a sum are the same integer, they represent different vertices. Each remaining choice for $J$ gives a hyperedge consisting of $J$, the labels that the choice gives to the edges of $J$, and the sums $s_v$ for $v\in W(J)$. Every hyperedge $e$ satisfies $|e|\le1+|J|+|W(J)|\le2\cdot10^{95}+2<10^{97}$. A matching gives at most one choice per piece, repeats no label, and gives distinct sums. Figure~\ref{fig:hyperedge} shows a choice and its hyperedge.

To forbid the sums in $\mathcal L\cup\mathcal R$, multiply the initial weight of a hyperedge $e$ representing a choice for $J$ by
\begin{equation}\label{eq:multiply}
 \prod_{v\in W(J)}\frac{\mathbf 1_{\{s_v\notin\mathcal L\cup\mathcal R\}}}{0.982\eta_{s_v}}.
\end{equation}
Denote the resulting weight by $w(e)$. The indicator ensures that a sum used by the matching is neither a leaf sum nor reserved. The denominator for $v$ is the probability that the integer $s_v$ avoids both sets, and with it the expected weighted degree of a piece is close to one, as we show in Step~3. Because of this division, the constant $0.95$ in \eqref{eq:pilot} must be less than $0.982\cdot0.998$; see Step~3.

For each $(a,\mathcal Z)$ let $h$ be the function on $E(\mathcal H)$ that takes the value $1$ on a hyperedge representing a choice for a piece $J$ if $J$ contains an exchange edge for which the values in \eqref{eq:requests} are pairwise distinct and belong to $\mathcal R\setminus\mathcal L$, and the value $0$ otherwise. Since a piece contains at most one exchange edge, summing $h$ over a matching counts these edges exactly.

\Needspace{5\baselineskip}
\begin{center}
\bfseries Step 2: estimating a single choice
\end{center}

We call an affine equation in the labels \defn{nontrivial} if it does not hold identically. Such an equation either never holds or has a nonzero coefficient. Hence a nontrivial affine equation in a set of at most $2\cdot10^{194}$ preliminary labels holds with probability at most $2\cdot10^5/m$. More generally, $q$ equations whose coefficient matrix has rank $q$ hold with probability at most $(2\cdot10^5/m)^q$. Indeed, fix all labels in the set except $q$ labels corresponding to a nonsingular $q\times q$ minor. The remaining labels are determined, and when we expose them successively, each has at least $\min_j m_j-2\cdot10^{194}\ge m/(2\cdot10^5)$ possible values.

Averaging the initial weights over the preliminary permutations gives exactly the distribution of the preliminary labels on $E_J$. Indeed, conditional on the fixed labels, the remaining labels in each $I_j$ are distributed uniformly among the free edges of index $j$. The initial weights give this same distribution on $J$. Thus expected weights can be computed from the preliminary labels on $E_J$.

We next estimate the effect of the leaf sums. After exposing at most $2\cdot10^{194}$ labels, specify at most $2\cdot10^{97}$ integers $s$ with distinct absolute values, none of which is an exposed label. The conditional probability that all these integers avoid $\mathcal L$ lies between
\begin{equation}\label{eq:urn}
 (1-10^{388}/e(H))\prod_s\eta_s\qquad\text{and}\qquad(1+10^{388}/e(H))\prod_s\eta_s .
\end{equation}
To see this, expose the locations of these absolute values in $[m]$ one at a time. At most $2\cdot10^{194}+2\cdot10^{97}$ labels of any interval have been exposed. For each index and each sign, the proportion of pendant edges with that sign at their leaves among the unexposed edges of that index differs from its initial value by at most $8\cdot10^{194}/\min_j m_j$. Dividing this error by $\eta_s\ge1/2000$ and multiplying the resulting bounds over the at most $2\cdot10^{97}$ integers gives \eqref{eq:urn}, since $\min_j m_j\ge m/(2\cdot10^5)$ and $m\ge e(H)$.

The same calculation and \eqref{eq:pi} show that the conditional probability that a given unexposed label occurs on an internal edge is at least $1/1010$.

\Needspace{5\baselineskip}
\begin{center}
\bfseries Step 3: estimating the expected weighted degrees
\end{center}

A vertex representing a sum $s$ has degree zero whenever $s\in\mathcal L\cup\mathcal R$. To obtain an upper bound that does not change abruptly when $s$ enters either set, let $\widehat d(s)$ be the sum of the weights of the hyperedges containing the sum $s$ with the indicator at $s$ in \eqref{eq:multiply} replaced by one. Keep the denominator. No factor at $-s$ occurs in the same product.

\begin{localclaim}\label{cl:expect}
The following estimates hold.
\begin{enumerate}[label=\textup{(\alph*)}]
\item For a piece $J$, $1-10^{485}/e(H)\le\mathbb E d_w(J)\le1+10^{485}/e(H)$. The upper bound holds also conditional on all fixed labels in $E_J$.
\item For a label $b$, conditional on $b$ lying on any given free edge in the preliminary permutations, $\mathbb E d_w(b)\le1+10^{485}/e(H)$.
\item For each sum $s$, $\mathbb E\widehat d(s)\le0.995$.
\item For each $(a,\mathcal Z)$ the indicator $h$ in Step 1 satisfies
\begin{equation}\label{eq:exp-score}
 \mathbb E\langle w,h\rangle\ge p(0.018/1100)^t.
\end{equation}
\end{enumerate}
\end{localclaim}

\begin{proof}
For (a), each condition used in Step 1 to discard a choice is a nontrivial equation in the labels on $E_J$. Indeed, every $v\in W(J)$ has degree at least two and distinct vertices have different incident edge sets. The latter follows from connectedness and $n\ge3$. There are at most $4\cdot10^{291}$ equalities. By Step 2, the expected initial weight discarded is at most $4\cdot10^{291}(2\cdot10^5/m)\le10^{388}/e(H)$. For each remaining choice, condition on its exposed labels. Since its sums have distinct absolute values, \eqref{eq:urn} and independence of the membership trials for $\mathcal R$ give conditional expectation between $1-10^{388}/e(H)$ and $1+10^{388}/e(H)$ for \eqref{eq:multiply}. This proves (a), including the conditional upper bound, for which we can ignore the weight discarded.

For (b), suppose that $b\in I_j$ lies on a given free edge. Before discarding choices the sum of the initial weights using $b$ is $k_j/k_j=1$. Indeed, a uniform injection of the edges of index $j$ of a piece into $T_j$ uses $b$ with probability equal to their number divided by $k_j$, and these numbers sum to $k_j$ over all pieces. In computing the contribution for a piece, specify the edge of the piece that receives $b$ from the injection. Conditional on this assignment, the other labels have the uniform permutation distribution on the remaining free edges of the relevant indices. This follows from symmetry among all labels of $I_j$ other than $b$. Since we have excluded $|s_v|=b$, \eqref{eq:urn} gives (b). A label on a fixed edge has weighted degree zero.

For (c), dropping the indicator at $s$ in \eqref{eq:multiply} and using \eqref{eq:urn} for the other sums give
\begin{equation}\label{eq:exp-sum}
 \mathbb E\widehat d(s)\le
 \frac{1+10^{388}/e(H)}{0.982\eta_s}
 \sum_{v\in W}\mathbb P\big(s(v)=s\text{ in the preliminary permutations}\big).
\end{equation}
At each $v\in W$, choosing the incident labels independently in their intervals and conditioning on distinctness gives the permutation distribution. The probability of a repetition is at most $\binom{10^{95}}2(2\cdot10^5/m)$, so conditioning increases each probability by a factor at most $1+10^{485}/e(H)$. Thus \eqref{eq:pilot}, \eqref{eq:pi} and \eqref{eq:exp-sum} give
\[
 \mathbb E\widehat d(s)\le\frac{0.95(1+10^{388}/e(H))(1+10^{485}/e(H))}{0.982\cdot0.998}\le0.995.
\]

For (d), fix an exchange edge $e$, and let $J$ be its piece. Call the sums $s_v$, $v\in W(J)$, of a choice its \defn{original sums}. We count choices for which the values in \eqref{eq:requests} are distinct, none is equal up to sign to an original sum, and none has absolute value equal to an exposed label. In the last condition allow the identity $|Z(b)|=b$ when $Z(b)=\pm b$, since $e$ is internal.

We verify that the additional excluded equalities are nontrivial. When both ends of $e$ are in $W$, the two residual sums use different nonempty sets of labels. If $e$ lies in a digon, the label of the other arc of the digon occurs in both sets, but another edge leaves the two-vertex set by connectedness. The expression $\tilde{s}_v+\epsilon(v,e)a$ has a nonzero constant term, whereas an original sum and an exposed label have constant term zero. Each $Z(b)$ uses only $b$, whereas $\tilde{s}_v$ does not use $b$ and every original sum has at least two labels. Finally, distinct functions in $\mathcal Z$ agree for at most one value of $b$. Hence each possible equality has probability at most $2\cdot10^5/m$. Including the exclusions in Step 1, there are fewer than $2\cdot10^{292}$ comparisons, so the expected initial weight lost is less than $10^{388}/e(H)$.

Apply \eqref{eq:urn} to the original sums. For the new values with absolute value in $[m]$, require each as yet unexposed absolute value to occur on an internal edge. This contributes a factor at least $(1/1010)^t$, since at most $t$ values are involved, and we need to test each absolute value only once. The new values are distinct and different from the original sums, so the probability that they all belong to $\mathcal R$, conditional on the original sums avoiding $\mathcal R$, is at least $0.018^t$. Thus the expected contribution for $e$ is at least $(1-10^{388}/e(H))^2(0.018/1010)^t\ge(0.018/1100)^t$. Summing over the $p$ exchange edges proves (d).
\end{proof}

\Needspace{5\baselineskip}
\begin{center}
\bfseries Step 4: prescribing several vertices of the hypergraph
\end{center}

We verify the bound \eqref{eq:overlap} with $N=e(H)$, the value with which we will apply Lemma~\ref{lem:round}. The direct upper bound $4000^{10^{97}}$ for the product in \eqref{eq:multiply} is too large. We first show how to avoid this factor when we sum the weights of many choices in the same piece.

For $j\in[10^5]$, an integer $c\in[-10^{95}m,10^{95}m]$ and $\sigma\in\{-1,1\}$, write
\[
 \bar{w}_j(c,\sigma)=\frac1{k_j}\sum_{b\in T_j}
 \frac{\mathbf 1_{\{|c+\sigma b|\ne b\}}\mathbf 1_{\{c+\sigma b\notin\mathcal L\cup\mathcal R\}}}
 {0.982\eta_{c+\sigma b}}.
\]
Let $\mathcal B$ be the event that all these averages are at most $1+10^{-99}$.

\begin{localclaim}\label{cl:coordinate}
We have $\mathbb P(\mathcal B^c)\le\exp(-e(H)^{0.6})$. On $\mathcal B$, the total weight of the choices for any one piece is at most $10^8$. If $q\ge1$ linearly independent affine equations are imposed on its free labels, the total weight is at most
\begin{equation}\label{eq:lin-mass}
 (10^{32}/e(H))^q.
\end{equation}
Here linear independence means that the coefficient matrix has rank $q$. Both bounds still hold if the indicator in \eqref{eq:multiply} at one vertex of $W(J)$ is replaced by one.
\end{localclaim}

\begin{proof}
We first bound the expectation of each average and then show that the averages are concentrated. At a given free edge of index $j$, expose its preliminary label $b$. When $|c+\sigma b|\ne b$, the upper bound in \eqref{eq:urn} for a single integer and independence of the membership trials for $\mathcal R$ give conditional expectation at most $1+10^{388}/e(H)$ for the summand. The other summands with $|c+\sigma b|=b$ vanish. Averaging over the $k_j$ free edges of index $j$ gives $\mathbb E\bar{w}_j(c,\sigma)\le1+10^{388}/e(H)$.

A transposition changes at most two labels in $T_j$ by replacement and the membership of at most four signed integers in $\mathcal L$. Since $b\mapsto c+\sigma b$ is injective, a bound on the change of the average is $4\cdot10^4/k_j$. The same bound holds for one membership trial in $\mathcal R$, and at most $m$ of these trials affect the average. Apply \eqref{eq:tail} with $\nu=2m(4\cdot10^4/k_j)^2$ and deviation $10^{-99}/2$. By $k_j\ge10^{-21}e(H)$, $m\le1000e(H)$ and $e(H)\ge10^{790}$, the exponent $(10^{-99}/2)^2/(2\nu)$ exceeds $e(H)^{0.64}$. Summing over the at most $2\cdot10^5(2\cdot10^{95}m+1)$ averages proves the probability bound.

Now fix an outcome in $\mathcal B$ and a piece $J$. First choose its labels independently and uniformly in the respective sets $T_j$. The probability of distinctness is at least $1-\binom{10^{97}}2/\min_j k_j>1/2$. Conditioning on distinctness gives the initial weights. We may therefore bound the total weight of the choices for $J$ by twice the corresponding expectation with independent labels.

Use the association at the end of Subsection~\ref{subsec:exchange}. At an associated vertex $v$ with $F_v=\{e\}$ the factor in \eqref{eq:multiply}, including the restriction $|s_v|\ne b_e$, depends on $b_e$ alone. Its expectation is $\bar{w}_j(s_0(v),\epsilon(v,e))\le1+10^{-99}$, where $j$ is the index of $e$. These factors are independent because their edges are distinct. By \eqref{eq:pi}, $1/(0.982\eta_s)\le3000$. Bound the one possible unassociated factor by $3000$. If the indicator of one factor is replaced by one, bound this factor by $3000$ as well.

With $q$ linearly independent equations, expose all labels except $q$ labels corresponding to a nonsingular $q\times q$ minor. Each of the $q$ determined labels has probability at most $10^{21}/e(H)$ and costs at most one further factor of $3000$. On dropping the remaining restrictions and averaging the separate factors, the bound for $q\ge0$ is
\[
 2\cdot3000^2(1+10^{-99})^{10^{97}}(3\cdot10^{24}/e(H))^q .
\]
This is less than $10^8$ for $q=0$ and at most $(10^{32}/e(H))^q$ for $q\ge1$, since $(1+10^{-99})^{10^{97}}\le\exp(0.01)$.
\end{proof}

Call a vertex of $\mathcal H$ representing a sum or a label a \defn{numerical vertex}. By \eqref{eq:affine}, prescribing two numerical vertices usually gives two linearly independent equations on the free labels. We call two numerical vertices of a hyperedge \defn{dependent} if their equations are linearly dependent. We first bound the number of pieces that contain two dependent numerical vertices. Consider the two lists
\begin{equation}\label{eq:lists}
 \big(s_0(v):|F_v|=1\big),\qquad
 \big(s_0(v)\pm s_0(u): F_v=F_u=\{uv\},\ u,v\in W\big),
\end{equation}
where both signs and both orders are included in the second list. Let $\mathcal A$ be the event that each integer occurs at most $e(H)^{0.018}$ times in the two lists together.

\begin{localclaim}\label{cl:pair-deg}
We have $\mathbb P(\mathcal A^c)\le e(H)^{-20}$. On $\mathcal A\cap\mathcal B$ every weighted codegree is at most $10^{170}e(H)^{-0.982}$ and \eqref{eq:overlap} holds. In estimating a codegree involving a vertex that represents a sum, we may replace the indicator of this sum in \eqref{eq:multiply} by one.
\end{localclaim}

\begin{proof}
We first bound $\mathbb P(\mathcal A^c)$, then the weighted codegrees, and finally the sum in \eqref{eq:overlap}. Each entry of the lists in \eqref{eq:lists} is a linear form in the fixed labels; we call its vector of coefficients a \defn{row}. Every row has a nonzero entry. For the first list use $d_G(v)\ge2$. For the second use an edge leaving $\{u,v\}$, which exists by connectedness. Split the second list into four lists according to the sign and the order, fixing an initial order for each pair. In each of the five lists a fixed label occurs in at most two rows, since the pairs in the second list are disjoint.

Any set of rows of one list has rank at least half the number of its rows. Indeed, take a basis of the columns of their coefficient matrix. Every row has a nonzero entry in some basis column, and each column has at most two nonzero entries. Let $q=\lfloor e(H)^{0.018}/10\rfloor$. If $\mathcal A$ fails, then some integer occurs on $q$ linearly independent rows of one list. For any $q$ linearly independent rows and a prescribed value, the probability that all of them take this value is at most $(2\cdot10^5/m)^q$ by Step 2, since the rows involve at most $2\cdot10^{95}q$ labels and $\min_j m_j-2\cdot10^{95}q\ge m/(2\cdot10^5)$. The lists contain at most $10e(H)$ entries, all in $[-2\cdot10^{95}m,2\cdot10^{95}m]$. Hence
\[
 \mathbb P(\mathcal A^c)\le (4\cdot10^{95}m+1)\binom{10e(H)}{q}\left(\frac{2\cdot10^5}m\right)^q
 \le (4\cdot10^{95}m+1)\left(\frac{6\cdot10^6}q\right)^q<e(H)^{-20}.
\]

Assume that $\mathcal A\cap\mathcal B$ holds. To prescribe a numerical vertex of $\mathcal H$ in a piece, we choose a \defn{position} for it, namely a free edge for a label or a vertex of $W(J)$ for a sum. The value of the vertex then gives one affine equation on the free labels of the piece. There are at most $10^{97}$ positions in each piece and at most $3e(H)$ in all pieces together.

We bound the weighted codegree of two vertices of $\mathcal H$ according to their types. Two pieces cannot lie in one hyperedge. For a prescribed piece and a numerical vertex, there are at most $10^{97}$ possible positions. For two numerical vertices that are not dependent, there are at most $3\cdot10^{97}e(H)$ possible pairs of positions, since the first of the at most $3e(H)$ positions determines the piece. Suppose that the two vertices are dependent. Then the two vertices are not both labels, since two labels in one hyperedge lie on different edges. A label and a sum at $v$ require $|F_v|=1$ and determine $s_0(v)$ for each of the two signs. Two sums at $u$ and $v$ require $F_v=F_u=\{uv\}$, since no two free edges are parallel, and eliminating the label of $uv$ prescribes $s_0(v)+s_0(u)$ or $s_0(v)-s_0(u)$. Thus \eqref{eq:lists} gives at most $4e(H)^{0.018}$ possible positions in the dependent case. By \eqref{eq:lin-mass}, every weighted codegree is at most
\[
 (10^{97}+4e(H)^{0.018})\frac{10^{32}}{e(H)}+3\cdot10^{97}e(H)\left(\frac{10^{32}}{e(H)}\right)^2\le10^{170}e(H)^{-0.982},
\]
also when the indicator of one sum is replaced by one.

We now bound the sum in \eqref{eq:overlap} for two distinct vertices $u$ and $v$ of a set $S$ with $|S|\le e(H)^{0.252}$; we call $u$ and $v$ the fixed vertices. We group the hyperedges $e$ according to the rank of the equations given by the numerical vertices in $e\cap S$. Each linearly independent equation multiplies the bound on the total weight by $10^{32}/e(H)$ by \eqref{eq:lin-mass}, and this outweighs the growth of the factor $10^{96(|e\cap S|-1)}$ and the number of possible positions and values. A hyperedge coming from a piece with one edge has at most four vertices, and its at most three numerical vertices give equations in a single label. These hyperedges contribute at most $(3+4e(H)^{0.018})\cdot10^{32}e(H)^{-1}\cdot10^{288}$.

Every other piece is a star with at least two edges. Up to sign, each coordinate vector occurs twice among the coefficient vectors of the equations of its numerical vertices, once for the label of an edge and once for the sum at its associated vertex. The only other coefficient vector is that of the sum at the center of the star, which is nonzero in every coordinate. For a hyperedge $e$, let $q$ be the rank of the coefficient vectors given by the numerical vertices in $e\cap S$. There are at most $2q+1$ such vectors, at most two when $q=1$, and at most $q+1$ when no two of them are linearly dependent.

Take a maximal linearly independent set of the coefficient vectors given by the two fixed vertices, and extend it to a basis of the coefficient vectors given by $e\cap S$. Each additional basis vector has at most $10^{97}|S|$ possible positions and values. Once the basis is given, \eqref{eq:lin-mass} bounds the total weight of the corresponding hyperedges by $(10^{32}/e(H))^q$, whatever the further equations are. In each case below, our bound on $|e\cap S|-1$ increases by three with each additional basis vector, and $10^{97}|S|\cdot10^{32}e(H)^{-1}\cdot10^{288}<1/2$. Hence summing over $q$ multiplies the bound for the smallest possible $q$ by less than two.

If the equations of the two fixed vertices have rank one, then $|e\cap S|-1\le3q-1$, since $e\cap S$ consists of at most $2q+1$ numerical vertices, at most two when $q=1$, and possibly the piece. The two fixed vertices have at most $10^{97}+4e(H)^{0.018}$ possible positions, as in the bound on the codegrees. These hyperedges therefore contribute at most $2(10^{97}+4e(H)^{0.018})\cdot10^{32}e(H)^{-1}\cdot10^{192}$.

Suppose that the equations of the two fixed vertices have rank two. If $e\cap S$ contains neither the piece nor two dependent numerical vertices, then $|e\cap S|-1\le q\le3q-4$, and these hyperedges contribute at most $2\cdot3\cdot10^{97}e(H)\cdot10^{64}e(H)^{-2}\cdot10^{192}$. Otherwise there are at most $|S|+4|S|^2e(H)^{0.018}$ possible pieces. Indeed, at most $|S|$ pieces lie in $S$, and for each of the at most $|S|^2$ pairs of numerical vertices in $S$ the dependent positions occur in at most $4e(H)^{0.018}$ pieces by \eqref{eq:lists}. There are at most $10^{194}$ positions for the two fixed vertices in such a piece, and $|e\cap S|-1\le2q+1\le3q-1$. These hyperedges contribute at most $2(|S|+4|S|^2e(H)^{0.018})\cdot10^{194}\cdot10^{64}e(H)^{-2}\cdot10^{480}$.

Substitute $|S|\le e(H)^{0.252}$ in these four bounds. The largest power of $e(H)$ that occurs is $e(H)^{-0.982}$. After multiplication by $e(H)^{0.53}$, every bound is therefore largest at $e(H)=10^{790}$, where it is less than $10^{-9}$. Hence the sum in \eqref{eq:overlap} is less than $4\cdot10^{-9}e(H)^{-0.53}<e(H)^{-0.52}$.
\end{proof}

\Needspace{5\baselineskip}
\begin{center}
\bfseries Step 5: obtaining the estimates simultaneously
\end{center}

In addition to the indicators in Step 1, let $h_{\rm max}$ take the value $|J|$, the number of free edges in $J$, on each hyperedge representing a choice for $J$. Then $\langle w,h_{\rm max}\rangle=\sum_J |J|d_w(J)$, where $\sum_J|J|=|F|$.

\begin{localclaim}\label{cl:conc}
Except with probability less than $1/100$, the event $\mathcal A\cap\mathcal B$ holds, every weighted degree is at most $1+2\cdot10^{-97}$, and
\[
 \langle w,h_{\rm max}\rangle\ge |F|-2\cdot10^{-97}e(H),\qquad
 \langle w,h\rangle\ge p(0.018/1100)^t-2\cdot10^{-97}e(H)
\]
for each indicator in Step 1.
\end{localclaim}

\begin{proof}
We compare two outcomes $\omega$ and $\omega'$ of the preliminary permutations and the membership trials for $\mathcal R$. Let $\operatorname{dist}(\omega,\omega')$ be the number of edges whose labels differ plus the number of integers whose membership in $\mathcal R$ differs, and write $r=\operatorname{dist}(\omega,\omega')$. We bound how much our quantities can change in terms of $r$, then modify them outside $\mathcal A\cap\mathcal B$, and finally apply \eqref{eq:tail}.

\smallskip\noindent\emph{A piece.}
For a piece $J$, condition on all the fixed labels in $E_J$ and compare two outcomes in $\mathcal B$. This conditioning is important, since changing just one of these labels may change all the sums at a vertex of $W(J)$. In the conditional space, a choice can be affected only if it uses a label added to or removed from some $T_j$, or if one of its sums changes membership in $\mathcal L\cup\mathcal R$. There are at most $2r$ such labels and $3r$ such sums. Each prescribes one equation for at most $10^{97}$ possible positions. By \eqref{eq:lin-mass} the resulting change in $d_w(J)$ is at most $10^{135}r/e(H)$.

\smallskip\noindent\emph{A label or a sum.}
For a label $b$, condition on the edge that carries $b$ in the preliminary permutations. If this edge is fixed, then the weighted degree of $b$ is zero. For a sum $s$ use $\widehat d(s)$ without conditioning. We show that for two outcomes in $\mathcal A\cap\mathcal B$ the change in either quantity is at most $10^{175}r\,e(H)^{-0.982}$.

Changing a fixed edge label directly affects at most two pieces, one for each end in $W$. The contribution of these at most $2r$ pieces to either quantity is at most $2r\cdot10^{129}/e(H)$ on each side of the comparison, by \eqref{eq:lin-mass} with $q=1$ and the at most $10^{97}$ positions in a piece. In the other pieces, a change in a set $T_j$ or in $\mathcal L\cup\mathcal R$ prescribes a second vertex of $\mathcal H$ in addition to the one under consideration. Indeed, when we consider $d_w(b)$ the edge carrying $b$ is given. When we consider $\widehat d(s)$ we have already omitted the indicator at $s$. The initial weight of a common choice is unchanged. By Claim~\ref{cl:pair-deg} the contribution of the at most $2r+3r$ changes is bounded by $5r\cdot10^{170}e(H)^{-0.982}$ on each side. This proves the desired bound.

\smallskip\noindent\emph{The weighted sums $\langle w,h\rangle$.}
We show that the change between two outcomes in $\mathcal A\cap\mathcal B$ is at most $10^{175}r\,e(H)^{0.018}$. By Claim~\ref{cl:coordinate}, a piece has weight at most $10^8$. For a label or sum, summing \eqref{eq:lin-mass} over the at most $3e(H)$ positions gives at most $3\cdot10^{32}$. This also bounds $\widehat d(s)$, by replacing the indicator at the prescribed position by one each time. Thus even with the factor $|J|\le10^{97}$ in $h_{\rm max}$ the changes already considered contribute at most $10^{138}r$ on each side. It remains to consider \eqref{eq:requests} for choices unchanged so far. A prescribed value of $Z(b)$ determines $b$. A prescribed value of $\tilde{s}_v+\epsilon(v,e)a$ determines $\tilde{s}_v$ for each of the two signs. If $|F_v|=1$, then $\tilde{s}_v=s_0(v)$ and the first list in \eqref{eq:lists} gives at most $e(H)^{0.018}$ occurrences for each sign. If $|F_v|>1$, we have one nontrivial equation in each piece and the bound $3\cdot10^{32}$ on the total weight applies. For $|F_v|=1$ use the bound $10^8$ for each piece counted by the first list. Summing over at most $3r$ changed integers gives the required estimate.

\smallskip
We apply \eqref{eq:tail} to these functions. Each function depends on at most $2\cdot10^{98}m$ of the membership trials for $\mathcal R$. Indeed the sums at $W$ are in $[-10^{95}m,10^{95}m]$, and the other values in \eqref{eq:requests} are in this interval enlarged by $m$ at each end or in at most two translates of intervals of length $m$. The other trials do not affect the function, so they contribute nothing to $\nu$.

The bounds on the changes proved above hold only for outcomes in $\mathcal B$ or in $\mathcal A\cap\mathcal B$, whereas \eqref{eq:tail} needs such a bound for all outcomes. We therefore replace each function by one that agrees with it on these outcomes and satisfies such a bound everywhere. Let $\mathcal D$ be $\mathcal B$ for a piece and $\mathcal A\cap\mathcal B$ otherwise. Let $\Psi$ be one of these functions, and let $\mu$ be a number with $|\Psi(\omega)-\Psi(\omega')|\le\mu\operatorname{dist}(\omega,\omega')$ for all $\omega,\omega'\in\mathcal D$. Define
\[
 \Psi'(\omega)=\min\left\{10^{97}e(H),\ \min_{\omega'\in\mathcal D}
                 \big(\Psi(\omega')+\mu\operatorname{dist}(\omega,\omega')\big)\right\}.
\]
For a conditional estimate take the minimum only within that conditional space. Since $\operatorname{dist}$ satisfies the triangle inequality, $|\Psi'(\omega)-\Psi'(\omega')|\le\mu\operatorname{dist}(\omega,\omega')$ for all outcomes $\omega$ and $\omega'$. On $\mathcal D$, $\Psi'=\Psi$ by Claim~\ref{cl:coordinate} and the bounds just proved. Outside $\mathcal B$, the function $\Psi$ is at most $10^{97}e(H)\cdot4000^{10^{97}}$. Conditioning on given values of the fixed labels in $E_J$ increases $\mathbb P(\mathcal B^c)$ by a factor of at most $m^{10^{194}}$. The same bound applies to conditioning on the edge carrying a label. For $\mathcal A^c$ we condition at most on the edge carrying a single label, which costs a factor at most $m$. On $\mathcal B$ each of these functions is at most $10^{97}e(H)$, even if $\mathcal A$ fails. Hence the difference in expectations is at most
\[
 2\cdot10^{97}e(H)\cdot4000^{10^{97}}m^{10^{194}}\exp(-e(H)^{0.6})+2\cdot10^{97}e(H)m\,e(H)^{-20}<e(H)^{-10}.
\]
These estimates also give nonemptiness of the sets used for the minima. The events depend only on the permutations and on the membership trials for $[-10^{95}m,10^{95}m]$ enlarged by $m$ on each side. All relevant trials for a given function are therefore included in the preceding count.

There are at most $3\cdot10^{98}m$ exposure steps. Divide the weighted sums $\langle w,h\rangle$, including $\langle w,h_{\rm max}\rangle$, by $e(H)$. Then each step changes every function by at most $\mu=2\cdot10^{175}e(H)^{-0.982}$, so we may apply \eqref{eq:tail} to all the functions with $\nu=3\cdot10^{98}m\mu^2\le10^{455}e(H)^{-0.964}$. For a deviation of $10^{-97}$ the probability in \eqref{eq:tail} is at most $2\exp(-e(H)^{0.008})$. The bounds are uniform over the conditioning.

There are at most $m(1+2(4m^2+1))^2$ indicators and fewer than $e(H)^9$ quantities altogether. By Claim~\ref{cl:expect}\textup{(a)} we have $\mathbb E\langle w,h_{\rm max}\rangle\ge |F|-10^{485}$. This bound, \eqref{eq:exp-score}, and the individual degree estimates in Claim~\ref{cl:expect} give the assertion after summing the failure probabilities and adding $\mathbb P(\mathcal A^c)+\mathbb P(\mathcal B^c)$.
\end{proof}

\Needspace{5\baselineskip}
\begin{center}
\bfseries Step 6: choosing the matching and completing the labeling
\end{center}

We first check (3) in Case (II). Fix a vertex $y$ as in (3). Every internal edge contributes $\sigma$ times its label to $s(z)-s(y)$, so this difference is invariant under permutations of the internal labels. The labeling $f$ will be obtained from the preliminary permutations by permuting labels among the free edges, which are internal. It therefore suffices to bound the probability that $s(z)=s(y)$ in the preliminary permutations. If every pendant edge also has coefficient $\sigma$ in $s(z)-s(y)$, then this difference is $\sigma m(m+1)/2\ne0$. Otherwise fix a pendant edge $e$ with a different coefficient. From any preliminary permutation giving $s(z)=s(y)$, interchanging the label of $e$ with any internal label of the same index changes $s(z)-s(y)$ by a nonzero multiple of the difference of the two labels, and hence breaks the equality. There are at least $e(H)/(2\cdot10^5)$ such internal labels by Lemma~\ref{lem:indices}\textup{(a)}. Each resulting permutation arises in this way from at most one permutation, since returning to equality determines the internal label to interchange with the current label of $e$. Thus $s(z)=s(y)$ with probability at most $2\cdot10^5/e(H)$, and (3) fails with probability at most $2\cdot10^5|X|/e(H)<1/100$ by \eqref{eq:cover}.

Whenever the conclusions of Claim~\ref{cl:conc} hold, divide the positive weights by $1+2\cdot10^{-97}$ and delete the hyperedges of weight zero. The weighted degrees are then at most one, and Claim~\ref{cl:pair-deg} gives \eqref{eq:overlap}. The weighted sum of $h_{\rm max}$ is at most $|F|\le e(H)$ by summing over the pieces, and at least $|F|-10^{-95}e(H)$ by Claim~\ref{cl:conc}. There are fewer than $e(H)^{10}$ vertices and fewer than $e(H)^{10}$ functions. Choose the random matching $\mathcal M$ of Lemma~\ref{lem:round}, applied with $N=e(H)$, for $h_{\rm max}$ and the indicators in Step 1. If the conclusions of Claim~\ref{cl:conc} fail, let $\mathcal M=\emptyset$. A piece is \defn{matched} if $\mathcal M$ contains a hyperedge representing a choice for it.

For (2) we need that few pairs of residual sums at exchange edges in matched pieces are equal. Let $q_0$ count the unordered pairs of equal residual sums at exchange edges in different matched pieces that are given by different linear forms in the edge labels. If both forms use only fixed labels, then the probability of equality is at most $2\cdot10^5/m$ by Step 2, even without requiring the two pieces to be matched. Otherwise one of the forms involves a free label of its piece. Given the preliminary permutations and $\mathcal R$, fix a choice in the other piece. Equality then gives a nontrivial equation on the free labels of the first piece, and since $\mathcal B$ holds when $\mathcal M\ne\emptyset$, Claim~\ref{cl:coordinate} shows that the choices satisfying it have total weight at most $10^{32}/e(H)$. Summing \eqref{eq:double} over disjoint choices in the two pieces, and using that the weighted degree of the other piece is at most one, we find that the conditional probability of an equality between matched choices is at most $2\cdot10^{32}/e(H)$. This bound also holds when $\mathcal M=\emptyset$. There are at most $2p$ residual sums at exchange edges, so $\mathbb E\,q_0\le10^{33}p^2/e(H)$. By Markov's inequality, $q_0\le10^{35}p^2/e(H)$ except with probability at most $1/100$. By the preceding bounds and Lemma~\ref{lem:round}, the probability that this bound, Claim~\ref{cl:conc}, (3) when applicable, or \eqref{eq:single} fails is at most $3/100+1/10<1$. Fix an outcome in which none of them fails.

Label each matched piece according to its hyperedge in $\mathcal M$. By \eqref{eq:single} for $h_{\rm max}$, at most $2\cdot10^{-93}e(H)$ edges remain unlabeled. For each $j$, assign the unused labels of $T_j$ arbitrarily to the remaining free edges of index $j$, to obtain $f$. The leaves and the vertices of $W$ in matched pieces have pairwise distinct sums outside $\mathcal R\setminus\mathcal L$. Every other vertex lies in $X$ or is a vertex of $W$ in an unmatched piece, and such a vertex of $W$ is an end of one of the at most $2\cdot10^{-93}e(H)$ edges labeled arbitrarily. Hence at most $|X|+4\cdot10^{-93}e(H)$ vertices lie outside the set of vertices with pairwise distinct sums, which proves (1).

Fix $a,\mathcal Z,Y$ as in (2). By Claim~\ref{cl:conc} and \eqref{eq:single}, the matching contains at least
\[
 p(0.018/1100)^t-10^{-95}e(H)-10^{-93}e(H)
\]
choices counted by the corresponding indicator. Since $(0.018/1100)^2>2.6\cdot10^{-10}$, $(0.018/1100)^3>4.3\cdot10^{-15}$ and $(0.018/1100)^4>7\cdot10^{-20}$, by \eqref{eq:betas} this is more than $4\cdot10^{-89}e(H)$ in Case (I), $4\cdot10^{-54}e(H)$ in Case (II) and $4\cdot10^{-32}e(H)$ in Case (III), and more than $2.4\cdot10^{-27}e(H)$ in Case (III) if $|\mathcal Z|\le1$. The values in \eqref{eq:requests} for these choices belong to $\mathcal R\setminus\mathcal L$, so it remains to avoid
\[
 Y'=(S_f\cup Y)\cap(\mathcal R\setminus\mathcal L),\qquad
 |Y'|\le9(|X|+4\cdot10^{-93}e(H))+3
 \le\begin{cases}
 10^{-90}e(H) &\text{in Case (I)},\\
 10^{-67}e(H) &\text{in Cases (II) and (III)}.
 \end{cases}
\]
Indeed, only the at most $|X|+4\cdot10^{-93}e(H)$ vertices counted in the proof of (1) can have sums in $\mathcal R\setminus\mathcal L$, and $|Y|\le8d(f)+3\le8(|X|+4\cdot10^{-93}e(H))+3$. For the final bounds we used $|X|\le2\cdot10^{-92}e(H)$ in Case (I) and \eqref{eq:cover} otherwise.

We bound the number of these choices whose exchange edges are not available. Each $Z\in\mathcal Z$ is injective, so at most $2|Y'|$ of these choices give a value $Z(b)$ in $Y'$. The others fail only if some residual sum $\tilde s_v$ at their exchange edge satisfies $\tilde s_v+\epsilon(v,e)a\in Y'$, that is, $\tilde s_v\in(Y'-a)\cup(Y'+a)$. Let $q$ count the residual sums at exchange edges in the matched pieces that lie in this set, and for each integer $s$ let $q_s$ be the number of them equal to $s$. Then $\sum_sq_s=q$, and $\sum_sq_s^2$ counts the ordered pairs of these residual sums with equal values, including the $q$ pairs of a residual sum with itself. A given residual sum is equal to at most one other residual sum in its piece and to at most one other residual sum given by the identical linear form. Indeed, the form has nonempty support, each edge has two ends, and no two exchange edges meet in $W$. All other equal pairs are counted by $q_0$, which gives at most $2q_0$ ordered pairs. If $Y'\ne\emptyset$, the Cauchy--Schwarz inequality over the at most $2|Y'|$ integers $s$ gives
\[
 \frac{q^2}{2|Y'|}\le\sum_sq_s^2\le 3q+2q_0\le3q+2\cdot10^{35}p^2/e(H) .
\]
Solving this quadratic inequality for $q$ gives $q\le6|Y'|+2p\sqrt{10^{35}|Y'|/e(H)}$, and this also holds when $Y'=\emptyset$, since then $q=0$. Hence the number of excluded choices is at most
\[
 2|Y'|+q\le8|Y'|+2p\sqrt{10^{35}|Y'|/e(H)},
\]
which is less than $10^{-89}e(H)$ in Case (I), $10^{-54}e(H)$ in Case (II) and $10^{-32}e(H)$ in Case (III), by \eqref{eq:betas} and the bounds on $|Y'|$. This proves (2) and completes the proof of Lemma~\ref{lem:reserve}.
\hfill\(\square\)

\subsection{Completion of the labeling}\label{sec:finish}

We complete the proof of Theorem~\ref{thm:fewmany} by breaking the remaining equalities, one at a time, with the exchange edges and the labeling of Subsection~\ref{subsec:structure}.

\begin{proof}[Proof of Theorem~\ref{thm:fewmany}]
Start with the labeling $f$ in Lemma~\ref{lem:reserve}. As in Section~\ref{sec:heavy}, we break one equality at a time without creating any new equality, so that $d(f)$ decreases at each step by Lemma~\ref{lem:progress}\textup{(2)}. The number of steps needed is at most
\begin{equation}\label{eq:steps}
 d(f)\le |X|+4\cdot10^{-93}e(H)\le
 \begin{cases}
 3\cdot10^{-92}e(H) &\text{in Case (I)},\\
 4\cdot10^{-69}e(H) &\text{in Cases (II) and (III)}.
 \end{cases}
\end{equation}
Each step changes at most four internal labels. After $j<d(f)$ steps let $Y$ consist of the current sums outside $S_f$. Then $|Y|\le8j$, since at most eight vertices change sums in one step. Discard an exchange edge from further use if a label at one of its ends in $W$ has changed in an earlier step. Since no two exchange edges meet in $W$, we discard at most $8j$ edges. The others still have their initial labels and residual sums.

\smallskip\noindent\emph{Choosing an edge.}
Suppose $s(x)=s(y)$ for distinct vertices $x,y$. By \eqref{eq:ratio} the graph $H$ has at least three vertices, so Lemma~\ref{lem:progress}\textup{(1)} gives an internal edge $e$ incident with exactly one of $x$ and $y$. We modify this choice in just one situation.

In Case (II) let $\sigma$ be the common sign of the exchange edges at $z$. Before and after every step we have
\begin{equation}\label{eq:common-large}
 |s(z)|\ge 10^{-5}d_G(z)m-4d(f)m>2\cdot10^{95}m
\end{equation}
by Lemma~\ref{lem:indices}\textup{(c)}, \eqref{eq:steps} and $d_G(z)\ge10^{-39}e(H)$. Indeed, each step changes at most four labels at $z$, each by less than $m$. If $z$ belongs to the pair, say $x=z$, then $y\in X$ since every vertex outside $X$ has degree at most $10^{95}$. By Lemma~\ref{lem:reserve}\textup{(3)} we may choose an internal edge $e$ satisfying
\begin{equation}\label{eq:different}
 \epsilon(z,e)-\epsilon(y,e)\ne\sigma .
\end{equation}
In this situation we use such an edge, whether or not it meets the pair.

Let $a$ be the current label of $e$. If $e$ receives label $b$, its end $v$ has new sum
$Z_v(b)=s(v)+\epsilon(v,e)(b-a)$, provided no other edge at $v$ changes. Let $\mathcal Z$ consist of these functions for the two ends of $e$, omitting $z$ in Case (II). The constant terms have absolute value at most $2m^2$. Identical functions are included just once, since the corresponding sums are already equal.

\medskip\noindent\emph{Cases (I) and (II).}
Choose an exchange edge available for $(a,\mathcal Z,Y)$ that has not been discarded and misses $x,y$ and the ends of $e$, with $z$ excepted in Case (II). By Lemma~\ref{lem:reserve}\textup{(2)}, more than $2\cdot10^{-89}e(H)$ such edges remain in Case (I) and more than $2\cdot10^{-54}e(H)$ in Case (II), since at most $8j$ discarded edges and at most four exchange edges at $x$, $y$ and the ends of $e$ are excluded, and $j<d(f)$ satisfies \eqref{eq:steps}. Interchange its label $b$ with $a$. The new sums in \eqref{eq:requests} are pairwise distinct and avoid all current sums. This settles Case (I), since exactly one of $s(x)$ and $s(y)$ changes. In Case (II) only comparisons with $z$ remain.

The change at $z$ is $(\epsilon(z,e)-\sigma)(b-a)$. By \eqref{eq:common-large} we need only compare its sum with sums on $X\setminus\{z\}$. For $v\in X\setminus\{z\}$ the change is $\epsilon(v,e)(b-a)$, since the other end of the exchange edge lies in $W$. For each $v$ whose sum differs from $s(z)$ before the interchange, the difference of the new sums at $z$ and $v$ is $s(z)-s(v)$ plus $(\epsilon(z,e)-\sigma-\epsilon(v,e))(b-a)$. If the coefficient of $b-a$ is zero, there is no equality; otherwise equality determines $b$. Since $|X|\le3\cdot10^{-69}e(H)<2\cdot10^{-54}e(H)$ by \eqref{eq:cover}, a suitable exchange edge remains. If $x=z$, \eqref{eq:different} distinguishes $z$ and $y$. Otherwise exactly one of $s(x)$ and $s(y)$ changes.

\medskip\noindent\emph{Case (III).}
Here the exchange edges meet many vertices of $U$. An interchange of $a$ with the label $b$ of an exchange edge changes the sum at its end $u\in U$ by $\sigma(a-b)$, where $\sigma$ is the common sign at $U$. For each current sum and each $u\in U$ at most one $b$ gives equality, but summed over $U$ these exclusions may be too many. We therefore add a second interchange, so that the new sum at the first vertex of $U$ also depends on the label of a second exchange edge. To keep the new sums at the vertices of $U$ large in absolute value, so that few current sums can equal them, exclude the exchange edges at each $u\in U$ with $|s(u)|\le(10^{45}+4)m$. At any such $u$ incident with an exchange edge, $|s(u)|$ has decreased by at least $10^{-5}d_G(u)m/2$ since the start, by Lemma~\ref{lem:indices}\textup{(c)} for $f$ and $d_G(u)\ge10^{53}$. At most $4j$ labels have changed, and each changed label alters the sums at its ends by at most $2m$ in total. Thus the total decrease is at most $8jm$, and these vertices satisfy
\[
 \sum_u d_G(u)\le 16\cdot10^5j<10^{-61}e(H).
\]

Index the exchange edges by $[p]$. When applying Lemma~\ref{lem:reserve}\textup{(2)}, exclude also the discarded edges and the exchange edges incident with $x,y$, the ends of $e$, or, if needed, one additional vertex of $U$. Each of these vertices excludes at most $10^{-39}e(H)$ exchange edges, by Case (III) for vertices in $U$ and disjointness in $W$ for the others. The total number excluded is at most $8j+10^{-61}e(H)+5\cdot10^{-39}e(H)<5\cdot10^{-33}e(H)$.

At each vertex of $U$ pair the remaining edges available for $(a,\mathcal Z,Y)$, leaving at most one unpaired. Either edge of a pair may serve as the first edge, with the other as its partner. By Lemma~\ref{lem:reserve}\textup{(2)} and \eqref{eq:cover}, there are at least $3\cdot10^{-32}e(H)-5\cdot10^{-33}e(H)-|U|>2\cdot10^{-32}e(H)$ possible first edges. Denote the label of the exchange edge indexed by $i$ by $b_i$. For a first edge indexed by $i$, denote its partner by $e'_i$, the label of $e'_i$ by $b'_i$, and their common end in $U$ by $w_i$. Consider interchanging $a$ and $b_i$.

Let $v$ be the end of $e'_i$ in $W$, and let $Z(b)=s(v)+\epsilon(v,e'_i)(b-b'_i)$. Add the at most three new sums in \eqref{eq:requests} from the first interchange to $Y$, obtaining $Y_i$. Choose an exchange edge, indexed by $k$, that is available for $(b'_i,\{Z\},Y_i)$, excluding $w_i$ as the additional vertex. Since $|Y_i|\le8d(f)+3$, Lemma~\ref{lem:reserve}\textup{(2)} leaves at least $1.8\cdot10^{-27}e(H)-5\cdot10^{-33}e(H)>1.25\cdot10^{-27}e(H)$ exchange edges after these exclusions. Let $w'_k$ be its end in $U$. We propose to interchange $b_k$ and $b'_i$ at the same time, as in Figure~\ref{fig:exchange}. Availability always refers to $f$. The exclusion of discarded edges ensures that the labels and residual sums used in these tests are still current. The first test gives the new sums at the ends of $e$ and at the end in $W$ of the first exchange edge, and the second gives the new sums at the ends in $W$ of $e'_i$ and of the edge indexed by $k$. Since $Y_i$ contains the sums of the first test, these at most five new sums are pairwise distinct and avoid all current sums, so they create no new equality.

\begin{figure}[!htbp]
\centering
\begin{tikzpicture}[of diagram]
\draw[of red] (0,0)--(2.35,0) node[midway,above=3pt] {$a\longmapsto b_i$};
\draw[of red] (4,0)--(6.5,.82) node[midway,above=5pt] {$b_i\longmapsto a$};
\draw[of blue] (4,0)--(6.5,-.82) node[midway,below=5pt] {$b'_i\longmapsto b_k$};
\draw[of blue] (8.85,0)--(11.25,0) node[midway,above=3pt] {$b_k\longmapsto b'_i$};
\node[of vertex] at (0,0) {};
\node[of vertex] at (2.35,0) {};
\node[below=2pt] at (1.175,0) {$e$};
\node[of open vertex,label=left:$w_i$] at (4,0) {};
\node[of open vertex,label=left:$w'_k$] at (8.85,0) {};
\node[of vertex] at (6.5,.82) {};
\node[of vertex] at (6.5,-.82) {};
\node[of vertex] at (11.25,0) {};
\end{tikzpicture}
\caption{An exchange in Case (III). The solid red edges interchange $a$ and $b_i$. The dashed blue edges interchange $b'_i$ and $b_k$. The open circles mark the two vertices of $U$ on the exchange edges. All other edges and the directions are omitted.}
\label{fig:exchange}
\end{figure}
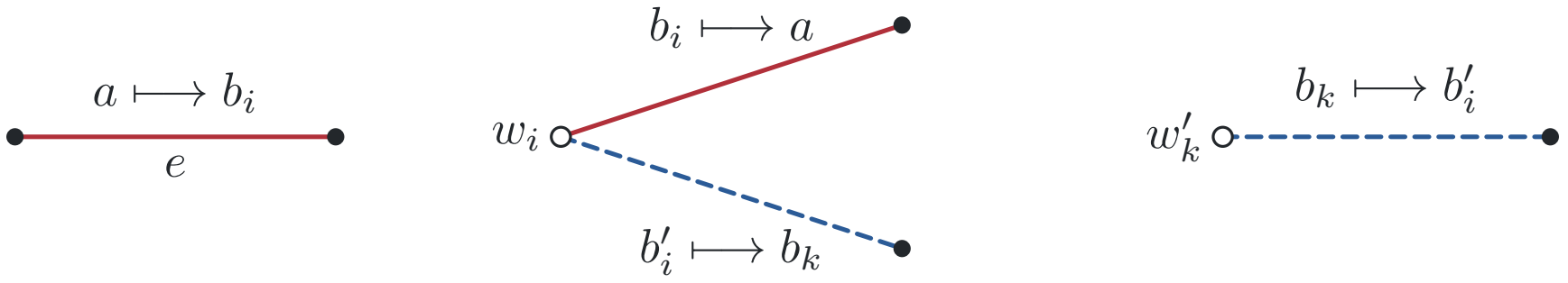

It remains to compare the sums at $w_i$ and $w'_k$. With $\sigma$ the common sign of the exchange edges at $U$, in terms of the sums before the step, the two new sums are
\begin{align*}
 s_{ik}&=s(w_i)+\sigma(a-b_i+b_k-b'_i),\\
 s'_{ik}&=s(w'_k)+\sigma(b'_i-b_k).
\end{align*}
Both have absolute value greater than $10^{45}m$, so they differ from the three new sums at the ends in $W$ of the exchange edges, whose degrees are at most $10^{20}$. At most $(m+1)/10^{45}$ current sums have absolute value greater than $10^{45}m$, since $\sum_v|s(v)|\le m(m+1)$. For fixed $i$, $s_{ik}$ is injective in $k$. For fixed $k$, $s'_{ik}$ is injective in $i$, since pairing makes the labels $b'_i$ distinct. Thus for each of the at most $p$ first edges $i$ and each such current sum, at most one $k$ makes $s_{ik}$ equal to it, and similarly for $s'_{ik}$ with the roles of $i$ and $k$ exchanged. Hence at most $2p(m+1)/10^{45}$ pairs give equality with a current sum.

Fix $i$ and a vertex $w'_k\in U$. Each comparison of $s_{ik}$ or $s'_{ik}$ with a new sum at an end of $e$ determines $b_k$, and equality of $s_{ik}$ and $s'_{ik}$ determines $2\sigma b_k$. Thus at most five values of $k$ are excluded for each $i$ and $w'_k$. In total we exclude at most
\[
 2p(m+1)/10^{45}+5p|U|<2.5\cdot10^{-59}e(H)^2
\]
pairs, since $m\le1000e(H)$, $|U|\le3\cdot10^{-69}e(H)$ and $p\le1.01\cdot10^{-17}e(H)$. There are at least $(2\cdot10^{-32}e(H))(1.25\cdot10^{-27}e(H))=2.5\cdot10^{-59}e(H)^2$ pairs, so a pair remains. The two interchanges create no new equality and change exactly one of $s(x)$ and $s(y)$.

Thus in each case the number of distinct sums increases. By \eqref{eq:steps} we obtain an antimagic labeling. This proves Theorem~\ref{thm:fewmany}.
\end{proof}

\section*{AI statement}
With constant input and direction from the authors, ChatGPT 6.2 Astra
was used to assist in developing the proofs and polishing the manuscript.
Claude Opus 5.5 was then used to revise the paper
in response to many rounds of direction and feedback from the authors.
The authors take full responsibility for the content of the manuscript.

\end{document}